\documentclass[11pt,reqno]{amsart}
\usepackage[a4paper,hmargin=25mm,top=21mm,bottom=20mm,
            headheight=13pt,headsep=15pt]{geometry}
\usepackage{mathtools,amssymb,tikz-cd,microtype}
\usepackage[hidelinks]{hyperref}
\hypersetup{pdfauthor={Shengyong Pan},
 pdftitle={Categorification of localized cyclotomic rings and the conjectures of Khovanov and Tian}}
\newtheorem{main}{Theorem}

\newtheorem{theorem}{Theorem}[section]
\newtheorem{lemma}[theorem]{Lemma}
\newtheorem{proposition}[theorem]{Proposition}
\newtheorem{corollary}[theorem]{Corollary}
\theoremstyle{definition}
\newtheorem{example}[theorem]{Example}
\newtheorem{definition}[theorem]{Definition}
\theoremstyle{remark}

\numberwithin{equation}{section}
\newcommand{\Z}{\mathbb Z}
\newcommand{\A}{\mathcal A}
\newcommand{\B}{\mathcal B}
\newcommand{\C}{\mathcal C}
\newcommand{\D}{\mathcal D}
\newcommand{\E}{\mathcal E}
\newcommand{\I}{\mathcal I}
\newcommand{\J}{\mathcal J}
\newcommand{\Q}{\mathcal Q}
\newcommand{\N}{\mathcal N}
\newcommand{\T}{\mathcal T}
\newcommand{\U}{\mathcal U}

\newcommand{\one}{\mathbf 1}
\newcommand{\spK}{K_0^{\mathrm{sp}}}
\newcommand{\Kb}{K^{\mathrm b}}
\newcommand{\Db}{D^{\mathrm b}}
\newcommand{\grmod}{\operatorname{grmod}}
\newcommand{\sg}{\underline{\operatorname{grmod}}}
\newcommand{\thick}{\operatorname{thick}}
\newcommand{\Hom}{\operatorname{Hom}}
\newcommand{\End}{\operatorname{End}}
\newcommand{\Ka}{\operatorname{Ka}}

\newcommand{\colim}{\varinjlim}
\newcommand{\id}{\mathrm{id}}
\newcommand{\kk}{\operatorname{vect}_k}
\newcommand{\tZ}{\otimes_{\Z}}
\newcommand{\tk}{\otimes_k}
\newcommand{\sh}[1]{\langle #1\rangle}
\newcommand{\OO}{\mathcal O_n^{\mathrm{LQ}}}
\newcommand{\On}{\mathbb O_n}
\newcommand{\Ext}{\operatorname{Ext}}
\newcommand{\HH}{\mathcal H}
\newcommand{\pr}{\operatorname{proj}}
\newcommand{\ac}{\mathcal A_L}
\newcommand{\EE}{\operatorname{E}}
\newcommand{\F}{\mathcal F}
\newcommand{\reg}{\operatorname{reg}}
\newcommand{\coker}{\operatorname{Coker}}
\newcommand{\gr}{\mathrm{gr}}
\newcommand{\K}{\mathbf K}
\newcommand{\KH}{\mathbf{KH}}

\title[Categorification of localized cyclotomic rings]
{Categorification of localized cyclotomic rings
 and the conjectures of Khovanov and Tian}
\author{Shengyong Pan}
\address{School of Mathematics and Statistics, Beijing Jiaotong University,
Beijing 100044, China}
\email{shypan@bjtu.edu.cn}
\date{}
\subjclass[2020]{Primary 18M05, 19A49. Secondary 16S88, 16W50, 18G80, 19D50.}
\keywords{Categorification, cyclotomic integers, Grothendieck ring,
Leavitt path algebra, algebraic $K$-theory, Verdier quotient}

\begin{document}

\begin{abstract}
We prove two conjectures of Khovanov and Tian. Let $k$ be a
field and $r,s$ positive integers. For $B_r=L_k(1,s+1)^{\otimes r}$
we show that $K_0(B_r)\simeq\Z/s\Z$ and $s^2K_1(B_r)=0$. We deduce that the additive Karoubi envelope
of their monoidal category has split Grothendieck ring $\Z[1/s]$.
For finite tensor products of Leavitt path algebras of finite
graphs we prove $K$-regularity and compute $K_0$ by the external
product. We also show that the Grothendieck ring of the quotient
of Laugwitz and Qi is $\Z[\zeta_n]$ if and only if $n$ has at
most two distinct prime divisors. By changing the generators of
the tensor ideal and allowing coefficients, we obtain an
idempotent complete monoidal triangulated category with
Grothendieck ring $\Z[\zeta_n,1/s]$ for all $n\geq2$ and $s\geq1$.
We compute the self-extension algebras of the units in both
quotients over $k$.
\end{abstract}
\maketitle

\section{Introduction}\label{sec:intro}

Let $k$ be a field and $s$ a positive integer. Khovanov and Tian
\cite{KT} gave a dg categorification of $\Z[1/2]$ over a field
of characteristic two. They also introduced a $k$-linear monoidal
category $\C_s$ and conjectured that the split Grothendieck ring
of its additive Karoubi envelope is isomorphic to $\Z[1/s]$.
Their other conjecture concerns the groups $K_0$ and $K_1$ of
the tensor powers of the Leavitt algebra $L_k(1,3)$.

Let $n\geq2$ and let $\zeta_n$ be a primitive complex $n$-th root
of unity. Put $\On=\Z[\zeta_n]$. In their work on the
categorification of $\On$, Laugwitz and Qi \cite[Section~1.4]{LQ}
proposed to combine their construction with that of Khovanov
and Tian to categorify $\On[1/n]$.

In this paper we prove the two conjectures of Khovanov and Tian
and give a categorification of $\On[1/s]$ for arbitrary $s$.
We begin with a result on tensor products of Leavitt path algebras.
For a finite directed graph $E$, let $L_k(E)$ be its Leavitt path
algebra over $k$. We write $L_k(1,d)$ for the algebra of the
graph with one vertex and $d$ loops. Recall that a ring $R$ is
$K$-regular if the inclusion $R\to R[t_1,\ldots,t_m]$ induces
an isomorphism on $K_i$ for all $i\in\Z$ and $m\geq1$.

\begin{main}\label{thm:graphs}
Let $E_1,\ldots,E_r$ be finite directed graphs, where $r\geq1$,
and put
\[
 R=L_k(E_1)\tk\cdots\tk L_k(E_r).
\]
Then $R$ is $K$-regular, $K_i(R)=0$ for all $i<0$, and the
external product induces an isomorphism
\[
 K_0(L_k(E_1))\tZ\cdots\tZ K_0(L_k(E_r))
 \xrightarrow{\ \sim\ }K_0(R).
\]
In particular, if $R=\bigotimes_{j=1}^r L_k(1,s_j+1)$ with
$s_j\geq1$ and $g=\gcd(s_1,\ldots,s_r)$, then
\[
 K_0(R)\simeq\Z/g\Z,\qquad
 [R]\longmapsto\overline{1},\qquad
 g^2K_i(R)=0\quad(i\in\Z).
\]
\end{main}

Ara, Brustenga and Corti\~nas \cite[Theorems~7.6 and~8.6]{ABC}
computed the algebraic $K$-theory of Leavitt path algebras with
regular supercoherent coefficients and their homotopy $K$-theory
with arbitrary coefficients. Since $L_k(E)$ is regular supercoherent
\cite[Lemma~6.1]{AC}, it follows from a result of Corti\~nas
and Montero \cite{CMH} that $L_k(E_1)\tk L_k(E_2)$ is $K$-regular.
To apply the same argument to more than two factors, one would
need regular supercoherence of the intermediate tensor products.
For related results on algebraic Cuntz--Pimsner rings and
Steinberg algebras, see \cite{Les,CL}.

We use the $\Z^r$-grading of $R$. If $W$ is a finite direct sum
of shifts of $R_R$, then $\End_{\gr R}(W)$ is a directed union
of finite products of full matrix algebras over $k$. This holds
also when the graphs have sinks. The vanishing theorem of Bartels
and L\"uck \cite{BL} and the Farrell--Jones theorem with
coefficients then imply that $R$ is $K$-regular.

Let $X$ and $\one$ be the generator and the unit of $\C_s$,
respectively. Denote by $\D_s=\Ka(\C_s)$ the idempotent
completion of its additive closure. In $\D_s$ we have
\begin{equation}\label{intro:relation}
 X\simeq\one\oplus X^{\oplus(s+1)}.
\end{equation}
Thus $s[X]=-[\one]$ in $\spK(\D_s)$, and there is a ring
homomorphism $\Z[1/s]\to\spK(\D_s)$ sending $1/s$ to $-[X]$.
The question is whether passing to direct summands introduces
further generators or relations. Put $B_r=L_k(1,s+1)^{\otimes r}$
for $r\geq1$.

\begin{main}\label{thm:kt}
For each $r\geq1$, we have
\[
 K_0(B_r)\simeq\Z/s\Z,\qquad
 [B_r]\longmapsto\overline{1},\qquad
 s^2K_1(B_r)=0.
\]
Moreover, there is a ring isomorphism
\[
 \spK(\D_s)\xrightarrow{\ \sim\ }\Z[1/s],\qquad
 [X^{\otimes r}]\longmapsto(-1/s)^r\quad(r\geq0).
\]
\end{main}

For $s=2$, the first assertion proves \cite[Conjecture~4.2]{KT}.
In particular, $4K_1(B_r)=0$ for all $r\geq1$. The second
assertion proves \cite[Conjecture~4.3]{KT}. Both hold over an
arbitrary field.

Put $X_0=\one$, $X_r=X^{\otimes r}$ and $A_r=\End_{\C_s}(X_r)$.
For $r\geq1$, let $J_r$ be the ideal of maps factoring through
finite direct sums of $X_{r-1}$. By \cite{KT}, $A_r/J_r\simeq B_r$.
Using local units in $J_r$ and Theorem~\ref{thm:graphs}, we show
that $K_0(A_r)$ is infinite cyclic with generator $[A_r]$ and that
the inclusion of $\operatorname{add}(X_{r-1})$ in
$\operatorname{add}(X_r)$ induces multiplication by $-s$ on $K_0$.
Taking the direct limit gives the second assertion. We shall also need this calculation
over Laurent polynomial rings.

For $n$ a product of two distinct odd primes, Mirmohades
\cite[Theorem~5.3]{Mi1} categorified $\On$ by taking a quotient
of a stable category of bigraded modules. Laugwitz and Qi
\cite{LQ} used a single grading for arbitrary $n$.

Write
\[
 n=\prod_{i=1}^t p_i^{a_i},\qquad
 m=\prod_{i=1}^t p_i,\qquad
 c=n/m,\qquad h_i=n/p_i,\qquad N=n^2/m,
\]
where $p_1,\ldots,p_t$ are distinct primes. For the cyclotomic
construction we assume that $k$ contains a primitive $N$-th root
of unity $q$. Following \cite[Definitions~3.5 and~4.4]{LQ}, put
\[
 H=k[d_1,\ldots,d_t]/(d_1^{p_1},\ldots,d_t^{p_t}),\quad
 |d_i|=h_i,\quad V_i=H/(d_j\mid j\ne i),\quad W_i=H/(d_i).
\]
For $t>1$, Laugwitz and Qi use direct summands of modules
filtered by shifts of the $W_i$ to define their tensor ideal
\cite[Definitions~4.5 and~4.12]{LQ}. We denote their quotient
category \cite[Definition~5.6]{LQ} by $\OO$.

Let $\Lambda=\Z[v,v^{-1}]$, where $v$ denotes the class of
the grading shift by one. For a monoidal triangulated category
$\U$, put
\[
 \EE(\U)=\bigoplus_{j\in\Z}\Hom_\U(\one,\one[j]),
\]
with multiplication given by composition with shifts, as in
\cite[(2.7)]{LQ}.

\begin{main}\label{thm:published}
The category $\OO$ is idempotent complete. If $t=1$, then
$K_0(\OO)\simeq\On$. If $t\geq2$, then there is a ring
isomorphism
\[
 K_0(\OO)\simeq\Lambda/(D_m(v^c)),\qquad
 D_m(y)=\prod_{\substack{d\mid m\\d>1}}
                 \Phi_d(y)^{\omega(d)-1},
\]
where $\omega(d)$ denotes the number of distinct prime divisors
of $d$. Moreover, there is an isomorphism of graded algebras
\[
 \EE(\OO)\simeq
 \begin{cases}
 k & \text{if }t=1,\\
 k[z^{\pm1}] & \text{if }t=2,\\
 k\oplus M & \text{if }t\geq3,
 \end{cases}
 \qquad
 M=\bigoplus_{i=1}^{t}
   \ \bigoplus_{\mathbf a\in\Z_{>0}^{t-1}}k e_{i,\mathbf a}.
\]
Here $|z|=0$, $|e_{i,\mathbf a}|=t-2$ and $M^2=0$.
\end{main}

For $t\leq2$ we recover the formula in \cite[Theorem~5.15]{LQ}.
For $t\geq3$, the factor $\Phi_n(v)$ occurs in $D_m(v^c)$ with
multiplicity $t-1$. For instance, $K_0(\mathcal O_{30}^{\mathrm{LQ}})$
is free abelian of rank $30$, whereas $\mathbb O_{30}$ has
rank $8$. The calculation of $\EE(\OO)$ answers the question
in \cite[Remark~5.11]{LQ}.

To categorify $\On$ for arbitrary $n$, we take the thick
subcategory generated by the shifts of the $V_i$ in place of
the $W_i$. For $t=2$ we have $V_1=W_2$ and $V_2=W_1$.
We allow coefficients in an essentially small idempotent complete
$k$-linear additive monoidal category $\A$ with $k$-bilinear
tensor product. Let $\kk$ be the category of finite-dimensional
$k$-vector spaces. For $P\in\A$, denote by $P\sh a$ the object
with coefficient $P$ in degree $a$ and all $d_i$ acting as zero.

\begin{main}\label{thm:local}
There is a monoidal triangulated category $\Q_n(\A)$,
functorial in $\A$, and a natural ring isomorphism
\[
 \spK(\A)\tZ\On\xrightarrow{\ \sim\ }K_0(\Q_n(\A)),
 \qquad [P]\otimes\zeta_n^a\longmapsto[P\sh a].
\]
The categories $\Q_k=\Q_n(\kk)$ and $\Q_n(\D_s)$ are
idempotent complete. The canonical functor
$\Q_k\to\Q_n(\D_s)$ is fully faithful, and there is a ring
isomorphism
\[
 K_0(\Q_n(\D_s))\xrightarrow{\ \sim\ }\Z[\zeta_n,1/s],
 \qquad [X_r\sh a]\longmapsto(-1/s)^r\zeta_n^a.
\]
There is a monoidal Verdier quotient functor
$\OO\to\Q_k$, which is an equivalence for $t\leq2$.
For all $t$, we have
\[
 \EE(\Q_k)\simeq k[z_1^{\pm1},\ldots,z_{t-1}^{\pm1}]
\]
concentrated in degree zero.
\end{main}

Taking $s=n$ gives the categorification proposed in
\cite[Section~1.4]{LQ}. The grading shift of the unit and the
object $X$ represent $\zeta_n$ and $-1/s$, respectively.

Barwick, Glasman, Hoyois, Nardin and Shah \cite{BGHNS} realized
localizations of $\Z$ as Grothendieck groups of stable categories.
Levy \cite[Theorem~9]{Levy} realized both $\Z[1/s]$ and $\On[1/s]$
as Grothendieck rings of rigid symmetric monoidal stable categories.
Here we compute the Grothendieck rings of $\D_s$, $\OO$ and
$\Q_n(\A)$ and determine for which $\A$ the category $\Q_n(\A)$
is idempotent complete (Theorem~\ref{thm:completion}).

The paper is organized as follows. In Section~\ref{sec:leavitt} we prove Theorem~\ref{thm:graphs}
and the first assertion of Theorem~\ref{thm:kt}. In
Section~\ref{sec:envelope} we finish the proof of Theorem~\ref{thm:kt}.
In Sections~\ref{sec:old} and~\ref{sec:graded} we compute the
Grothendieck rings of $\OO$ and $\Q_n(\A)$, respectively.
Section~\ref{sec:change} deals with change of coefficients and
self-extensions of the unit. In Section~\ref{sec:completion} we
prove the assertions on idempotent completeness in
Theorems~\ref{thm:published} and~\ref{thm:local}.

Throughout this paper, tensor products are taken over $k$
and modules are right modules unless otherwise stated.
We denote by $\pr R$ the category of finitely generated
projective right $R$-modules and by $\gr R$ the category
of graded right $R$-modules with morphisms of degree zero.
For a graded module $M$, we put $(M\sh a)_b=M_{b-a}$.
Our convention for the grading shift is opposite to that
in \cite[p.~561]{LQ}. Thus $M\sh a=M\{-a\}$ and
$v=v_{\mathrm{LQ}}^{-1}$. We denote by $\K$ and $\KH$
the nonconnective algebraic $K$-theory and homotopy
$K$-theory spectra, respectively. For additive categories,
we use the split exact structure.

\section{\texorpdfstring{$K$}{K}-regularity and tensor products of Leavitt path algebras}\label{sec:leavitt}

\subsection{A criterion for \texorpdfstring{$K$}{K}-regularity}\label{sec:criterion}

Let $\A$ be a small $k$-linear additive category. Write
$\A(U,V)=\Hom_\A(U,V)$ and $\End_\A(W)=\A(W,W)$, with
$fg=f\circ g$. For a commutative $k$-algebra $T$, let $\A_T$
have the same objects as $\A$ and $\A_T(U,V)=\A(U,V)\tk T$.
Write $\A[t]=\A_{k[t]}$ and $\A[\Z^\ell]=\A_{k[\Z^\ell]}$.

A right $\A$-module is a contravariant additive functor from $\A$
to abelian groups. A left $\A$-module is covariant. Following
\cite[Definition~6.2]{BL}, we call $\A$ regular coherent if each
finitely presented right module has a finite resolution by finitely
generated projectives. We allow the empty product of matrix
algebras, which is the zero algebra.

\begin{lemma}\label{lem:flat}
Suppose that for each $W\in\A$, the algebra $\End_\A(W)$ is a
directed union of unital subalgebras which are finite products of
full matrix algebras over $k$. Let $T=k[t_1,\ldots,t_m,u_1^{\pm1},
\ldots,u_\ell^{\pm1}]$. Then every finitely presented right or left
$\A_T$-module has a resolution of length at most $m+\ell$ by
finitely generated projectives. In particular, $\A_T$ is regular coherent.
\end{lemma}

\begin{proof}
Let $M$ be a finitely presented right $\A_T$-module. Choose a presentation
\[
 \A_T(-,W_1)\longrightarrow\A_T(-,W_0)\longrightarrow M\longrightarrow0.
\]
Put $W=W_0\oplus W_1$, $D=\End_\A(W)$ and $D_T=\End_{\A_T}(W)=D\tk T$.
For $H=\A_T(-,W)$ the actions of $a\in D_T$ are
\[
 x\cdot a=M(a)(x)\quad(x\in M(W)),\qquad
 a\cdot f=a\circ f\quad(f\in H(U)).
\]
With $D_T$ acting by precomposition, each $\A_T(W,W_i)$ is a
summand of the right regular module $D_T$. Thus $M(W)$ is finitely
presented over $D_T$.

Write $D=\bigcup_\lambda D_\lambda$ as above. A finite presentation
matrix for $M(W)$ has entries in some $D_\lambda\tk T$. Hence
\[
 M(W)\simeq N\otimes_{D_\lambda\tk T}D_T
\]
for a finitely presented right $D_\lambda\tk T$-module $N$.
Since $T$ is Noetherian of global dimension $m+\ell$ and
$D_\lambda\tk T$ is a product of matrix rings over $T$, $N$ admits
the stated resolution. Extension of scalars is exact since it
amounts to $-\otimes_{D_\lambda}D$ and $D_\lambda$ is semisimple.

Every $a\in D$ satisfies $a=aba$ for some $b$ in the same finite
stage. Thus $D$ is von Neumann regular and $\A(U,W)$ is flat
as a left $D$-module. Hence $H(U)\simeq D_T\otimes_D\A(U,W)$
is flat as a left $D_T$-module. For each right $\A_T$-module $V$,
evaluation gives
\[
 V(W)\otimes_{D_T}H(U)\longrightarrow V(U),\qquad
 x\otimes f\longmapsto V(f)(x).
\]
This map is balanced since $V(af)=V(f)V(a)$. It is an isomorphism
for $V=H$ and hence for each summand $\A_T(-,W_i)$. Taking
cokernels gives $M(W)\otimes_{D_T}H\simeq M$. The functor
$-\otimes_{D_T}H$ is exact at each object $U$ by the flatness
of $H(U)$ and sends summands of $D_T^b$ to summands of $H^b$.
Applying it to the resolution of $M(W)$ proves the assertion.

For left modules, apply the right module case to $\A^{\mathrm{op}}$,
since $M_d(k)^{\mathrm{op}}\simeq M_d(k)$ and $T$ is commutative.
\end{proof}

Let $G=\Z^r$ act strictly on $\A$ by $k$-linear automorphisms
$\Phi_g$. The crossed product $\A\rtimes G$ has the same objects
as $\A$, with
\[
 (\A\rtimes G)(P,Q)=\bigoplus_{g\in G}\A(\Phi_gP,Q).
\]
For $f\colon\Phi_gP\to Q$ and $h\colon\Phi_bQ\to U$, the composite
is $h\Phi_b(f)\colon\Phi_{b+g}P\to U$. We use the nonconnective
$K$-theory of \cite[Section~3]{BL}. In particular, the inclusion
of a full additive subcategory induces a weak equivalence if every
object is a retract of an object in the subcategory
\cite[Lemma~3.2(2)]{BL}.

\begin{lemma}\label{lem:assembly}
Suppose that $\A[\Z^\ell]$ is regular coherent for all $\ell\geq 0$.
Then the assembly map
\[
 H_i^G(EG;\K_{\A})\longrightarrow
 H_i^G(\mathrm{pt};\K_{\A})=K_i(\A\rtimes G)
\]
is an isomorphism for every $i\in\Z$.
\end{lemma}

\begin{proof}
For the orbit category spectrum $\K_{\A}$ we use the right
$G$-action $g^*=\Phi_{-g}$ on $\A$. In the notation of
\cite[(3.2)]{LS}, a morphism
$f\colon\Phi_gP\to Q$ corresponds to
\[
 P\xrightarrow{\Phi_{-g}(f)}g^*Q\xrightarrow{T_g}Q.
\]
This identification preserves composition since
$\Phi_{-b-g}(h\Phi_b(f))=\Phi_{-b-g}(h)\Phi_{-g}(f)$.
In particular, $H_i^G(G/H;\K_{\A})=K_i(\A\rtimes H)$ for $H\leq G$.

The group $G=\Z^r$ acts properly and cocompactly by translations
on the finite-dimensional CAT(0) space $\mathbb R^r$. Thus the
Farrell--Jones assembly map with coefficients for the family of
virtually cyclic subgroups is an isomorphism
\cite[Theorems~1.1 and~3.4]{Weg}. By the transitivity principle,
as in the proof of \cite[Lemma~14.2]{BL}, it remains to consider
the nontrivial virtually cyclic subgroups $H$ of $G$.

Such a subgroup is infinite cyclic. Write $H=\langle a\rangle$,
put $\Phi=\Phi_a$ and take $EH=\mathbb R$. The two endpoints of
a fundamental interval give the identity and $\K(\Phi^{-1})$ on
$\K(\A)$. The structural isomorphism $T_a\colon\Phi^{-1}Q\to Q$
corresponds to $1_Qt$ in $\A_\Phi[t,t^{-1}]$. With this convention
the proof of \cite[Lemma~7.5]{LS} identifies assembly for $H$
with the mapping torus map
\begin{equation}\label{eq:torus}
 T_{\K(\Phi^{-1})}\longrightarrow
              \K(\A_\Phi[t,t^{-1}])=\K(\A\rtimes H)
\end{equation}
in the twisted Bass--Heller--Swan decomposition. Since
$\A[\Z^\ell]$ is regular coherent for every $\ell\geq0$, the two
Nil terms vanish by \cite[Theorems~4.1(1) and~7.7]{BL}.
Thus \eqref{eq:torus} is a weak equivalence.
\end{proof}

\begin{proposition}\label{prop:criterion}
Let $R$ be a unital $\Z^r$-graded $k$-algebra. Suppose that for
every finite direct sum $W$ of shifts of the graded module $R_R$,
the algebra $\End_{\gr R}(W)$ is a directed union of finite
products of full matrix algebras over $k$ with common identity.
Then $R$ is $K$-regular.
\end{proposition}

\begin{proof}
Put $G=\Z^r$. Let $\F$ be the category of finite lists $(a_1,\ldots,a_l)$
in $G$. A list represents $\bigoplus_j R\sh{a_j}$, and morphisms
are maps of degree zero between the corresponding modules.
Adding $g$ to each entry and leaving morphism matrices unchanged
defines a strict action $\Phi_g$. Put $S_m=k[t_1,\ldots,t_m]$ in
degree zero and $\F_m=\F_{S_m}$.

Forgetting degrees and summing homogeneous components gives an
equivalence
\begin{equation}\label{eq:orbit}
       \F_m\rtimes G\simeq\{\text{finite free right }(R\tk S_m)
                                    \text{-modules}\}.
\end{equation}
Indeed, a map $R\sh{a+g}\to R\sh b$ of degree zero is determined
by the image of $1$, which belongs to $R_{a+g-b}$. Hence the
map on morphisms for one-term lists $a,b$ is
\[
 \bigoplus_{g\in G}R_{a+g-b}\tk S_m
             \xrightarrow{\ \sim\ }R\tk S_m.
\]
Writing elements as columns, we have $f_B\circ f_A=f_{BA}$,
where $f_A(x)=Ax$. Thus the identification respects composition.
Lists of zeros give all finite free modules. Passing to retracts in \eqref{eq:orbit}
and applying \cite[Lemma~3.2(2)]{BL}, we obtain
$\K(\F_m\rtimes G)\simeq\K(R\tk S_m)$.

By Lemma~\ref{lem:flat}, $\F_m[\Z^\ell]$ is regular coherent for all
$m,\ell\geq 0$. Apply \cite[Theorems~4.1(1) and~7.7]{BL} to $\F_m$
with the identity automorphism. The mapping torus summand is the
whole Laurent $K$-theory spectrum. In particular,
\[
 \operatorname{hofib}\bigl(\K(\F_m[t])
        \xrightarrow{t\mapsto 0}\K(\F_m)\bigr)\simeq 0.
\]
The inclusion $\F_m\to\F_m[t]$ is a section of evaluation.
Consequently $\K(\F)\to\K(\F_m)$ is a weak equivalence for each $m$.

The inclusions $\F\to\F_m$ commute with the action of $G$.
By Lemma~\ref{lem:assembly} we have a commutative diagram
\[
\begin{tikzcd}[column sep=3.2em,row sep=1.4em]
 H_i^G(EG;\K_{\F})\arrow[r,"\sim"]\arrow[d] &
 K_i(R)\arrow[d]\\
 H_i^G(EG;\K_{\F_m})\arrow[r,"\sim"] &
 K_i(R\tk S_m).
\end{tikzcd}
\]
The coefficient map is a weak equivalence on the free orbit
$G/1$. By the cellular filtration of $EG=\mathbb R^r$, the left
vertical map is an isomorphism. The right vertical map, induced
by $R\to R\tk S_m$ under \eqref{eq:orbit}, is therefore an
isomorphism as well.
\end{proof}

The last step also follows from \cite[Theorem~4.3]{KN}.
It suffices to compare the crossed products for the trivial and
infinite cyclic subgroups. For $\langle a\rangle\simeq\Z$ this
follows from naturality of \eqref{eq:torus}, since $\F\to\F_m$
commutes with $\Phi_{-a}$.

Let $K_0^{\gr}(R)$ be the split Grothendieck group of finitely
generated graded projective $R$-modules with degree zero maps.
For a finite graph without sinks, compare \cite[proof of Theorem~3]{Haz1}.

\begin{corollary}\label{cor:forget}
Under the assumptions of Proposition~\ref{prop:criterion},
$K_i(R)=0$ for $i<0$. Forgetting the grading induces an isomorphism
\[
 K_0^{\gr}(R)\big/\langle [P\sh a]-[P]\mid a\in\Z^r,\ 
                  P\in\pr^{\gr} R\rangle
       \xrightarrow{\ \sim\ }K_0(R),
\]
where $\pr^{\gr}R$ denotes the category of finitely generated
graded projective $R$-modules.
\end{corollary}

\begin{proof}
The idempotent completion of $\F$ is equivalent to $\pr^{\gr}R$.
Thus $K_0(\F)=K_0^{\gr}(R)$. Lemma~\ref{lem:flat} and
\cite[Theorem~12.1]{BL} give $K_i(\F)=0$ for $i<0$.
In the cubical filtration of $\mathbb R^r$ each orbit of $p$-cells
contributes $K_{i-p}(\F)$ in relative degree $i$. Hence negative
homology vanishes and the cellular sequence gives
\[
 K_0(\F)^{\oplus r}\xrightarrow{d}
 K_0(\F)\longrightarrow H_0^G(EG;\K_{\F})\longrightarrow 0.
\]
The edges in the coordinate directions give
$\operatorname{im}d=\sum_{j=1}^r\operatorname{im}((\Phi_{e_j})_*-1)$,
where the $e_j$ are the standard basis vectors. Reversing an edge
replaces the corresponding shift by its inverse and leaves this
subgroup unchanged. Thus the image is generated by the shift
relations. By
Lemma~\ref{lem:assembly} and \eqref{eq:orbit}, the map from the
vertex orbit followed by assembly is induced by forgetting degrees.
\end{proof}

\subsection{Tensor products of Leavitt path algebras}\label{sec:tensor}

Let $E=(E^0,E^1,\mathrm{s},\mathrm{r})$ be a finite directed graph. We write
$\reg(E)$ for the set of vertices which emit at least one edge.
Recall that $L=L_k(E)$ is generated by orthogonal idempotents
$v\in E^0$, edges $e\in E^1$ and ghost edges $e^*$, subject to
\[
 \begin{gathered}
 \mathrm{s}(e)e=e=e\mathrm{r}(e),\qquad \mathrm{r}(e)e^*=e^*=e^*\mathrm{s}(e),\\
 e^*f=\delta_{ef}\mathrm{r}(e),\qquad
 v=\sum_{\mathrm{s}(e)=v}ee^* \quad(v\in\reg(E)).
 \end{gathered}
\]
The identity is $\sum_{v\in E^0}v$. We allow paths of length zero.
For $p=e_1\cdots e_l$ put $p^*=e_l^*\cdots e_1^*$, and put $v^*=v$.
The elements $pq^*$ with $\mathrm{r}(p)=\mathrm{r}(q)$ span $L$, and
$\deg(pq^*)=|p|-|q|$ gives the usual $\Z$-grading.

Hazrat \cite{Haz2} proved that $L$ is graded von Neumann regular.
For the related covering graph construction, see
\cite[Corollary~5.3]{AHLS}. We give a direct description of the
matrix algebras needed here.

\begin{lemma}\label{lem:path}
Let $a_1,\ldots,a_l\in\Z$ and $W=\bigoplus_{i=1}^l L\sh{a_i}$.
Then $\End_{\gr L}(W)$ is a directed union of finite products
of full matrix algebras over $k$ with common identity.
\end{lemma}

\begin{proof}
The assertion is clear for $l=0$. Suppose that $l>0$. Since the
$j$-th generator of $W$ has degree $a_j$, left multiplication on
columns identifies $\End_{\gr L}(W)$ with the subalgebra of
$M_l(L)$ whose $(i,j)$-entries lie in $L_{a_j-a_i}$.
Let $\varepsilon_{ij}$ denote the usual matrix units.
Fix $N$ such that $N-a_i\geq 0$ for all $i$. For $h\leq N$ and
$v\in E^0$ put
\[
 \mathcal P_{h,v}=\{(i,p)\mid \mathrm{r}(p)=v,\ |p|=h-a_i\}.
\]
Keep the nonempty sets with $h=N$ or $v$ a sink. There are only
finitely many since $h\geq\min_i a_i$. The elements
\[
 \varepsilon_{ij}pq^*,\qquad (i,p),(j,q)\in\mathcal P_{h,v},
\]
have degree zero since $|p|-|q|=a_j-a_i$. They form matrix units.
Indeed, a retained path with index $j$ and length less than
$N-a_j$ ends at a sink. Thus two distinct retained paths with
index $j$ cannot be initial segments of one another, and
$q^*p'=0$ for such paths. Moreover, $p^*(pq^*)q=v\ne0$.
For the last assertion, consider the right $L$-module with basis
the infinite paths and the finite paths ending at sinks. A vertex
projects onto the paths starting there. Right multiplication by
$e$ deletes the initial edge $e$ and right multiplication by
$e^*$ prefixes $e$, with value zero when the operation is undefined.

Expanding each vertex up to length $N-a_i$ and stopping at sinks
gives
\[
 \sum_{h,v}\sum_{(i,p)\in\mathcal P_{h,v}}\varepsilon_{ii}pp^*=1_W.
\]
Thus the matrix units span a unital subalgebra
$D_N\simeq\prod_{h,v}M_{|\mathcal P_{h,v}|}(k)$.
If $h=N$ and $v$ emits an edge, then
\begin{equation}\label{eq:refine}
     \varepsilon_{ij}pq^*
        =\sum_{\mathrm{s}(e)=v}\varepsilon_{ij}(pe)(qe)^* .
\end{equation}
The remaining matrix units are unchanged. Hence $D_N\subseteq D_{N+1}$.
For any degree zero matrix entry $\varepsilon_{ij}pq^*$ we have
$|p|+a_i=|q|+a_j$. Iterating \eqref{eq:refine} up to level $N$
or a sink puts this entry in $D_N$ for all sufficiently large $N$.
\end{proof}

\begin{proposition}\label{prop:product}
For finite graphs $E_1,\ldots,E_r$, the algebra
$R=L_k(E_1)\tk\cdots\tk L_k(E_r)$ is $K$-regular.
\end{proposition}

\begin{proof}
Write $L_j=L_k(E_j)$ and give $R$ its $\Z^r$-grading. Let
$a_i=(a_{i1},\ldots,a_{ir})$, $1\leq i\leq l$, and put
\[
 W=\bigoplus_{i=1}^l R\sh{a_i},\qquad
 W_j=\bigoplus_{i=1}^l L_j\sh{a_{ij}},\qquad
 V=W_1\tk\cdots\tk W_r.
\]
Let $p$ project onto the summands of $V$ indexed by $(i,\ldots,i)$.
Then $pV\simeq W$, even when some shifts coincide. Comparing entries
gives
\[
 \End_{\gr R}(V)\simeq\bigotimes_{j=1}^r\End_{\gr L_j}(W_j),
 \qquad \End_{\gr R}(W)\simeq p\End_{\gr R}(V)p.
\]
By Lemma~\ref{lem:path}, $\End_{\gr R}(V)$ is a directed union of
finite products of full matrix algebras over $k$. The stages
containing $p$ are cofinal. Taking the corner at $p$ in each of
them gives the required description of $\End_{\gr R}(W)$, since
a corner of a full matrix algebra over $k$ is again a full matrix
algebra or zero. Now apply Proposition~\ref{prop:criterion}.
\end{proof}

For a finite graph $E$ define the homomorphism
\[
  \partial_E\colon\Z^{\reg(E)}\longrightarrow\Z^{E^0},
  \qquad v\longmapsto v-\sum_{\mathrm{s}(e)=v}\mathrm{r}(e).
\]
We use the same notation for the corresponding matrix acting on
finite direct sums of a spectrum or an abelian group.

\begin{proposition}\label{prop:triangle}
Let $S$ be a tensor product of finitely many Leavitt path algebras
of finite graphs, with the empty product equal to $k$.
For any finite graph $E$ there is a homotopy cofibre sequence
\begin{equation}\label{eq:graph}
 \K(S)^{\reg(E)}\xrightarrow{\partial_E}\K(S)^{E^0}
       \longrightarrow\K(S\tk L_k(E)).
\end{equation}
The map on the $v$-summand of the middle term is induced by the
functor $P\mapsto P\tk vL_k(E)$.
\end{proposition}

\begin{proof}
For a $K$-regular ring $T$, the comparison
$\K(T)\to\KH(T)$ is a weak equivalence. Indeed, each
$T[\Delta^q]\simeq T[t_1,\ldots,t_q]$, so this follows by
realizing the degreewise equivalence
$\K(T)\to\K(T[\Delta^\bullet])$. Apply this to $S$ and
$S\tk L_k(E)$ by Proposition~\ref{prop:product} and to $k$
by homotopy invariance.

For $\KH$, \eqref{eq:graph} is the graph triangle of
\cite[Theorem~8.6]{ABC} and
\cite[Proposition~5.2, Theorem~5.4 and Example~5.5]{CM}.
In the latter construction the vertex inclusion into the Cohn path
algebra followed by the quotient induces the second arrow. After
tensoring with $S$ the corresponding homomorphism is
\[
 S^{E^0}\longrightarrow S\tk L_k(E),\qquad
 (b_v)_v\longmapsto\sum_{v\in E^0}b_v\otimes v.
\]
On the $v$-factor, extension of scalars sends $P$ to $P\tk vL_k(E)$.
The result follows by naturality of the comparison.
\end{proof}

\begin{proof}[Proof of Theorem~\ref{thm:graphs}]
By Proposition~\ref{prop:product} and its proof, $R$ is $K$-regular
and satisfies the hypotheses of Corollary~\ref{cor:forget}.
Hence $K_i(R)=0$ for $i<0$. In particular $K_{-1}(S)=0$ for $S$
as in Proposition~\ref{prop:triangle}, including $S=k$.
It follows from \eqref{eq:graph} that
\begin{align*}
 K_0(S\tk L_k(E))
  &\simeq\coker\bigl(K_0(S)^{\reg(E)}
                     \xrightarrow{\partial_E}K_0(S)^{E^0}\bigr)\\
  &\simeq K_0(S)\otimes_{\Z}\coker\partial_E
   \simeq K_0(S)\otimes_{\Z}K_0(L_k(E)).
\end{align*}
Taking $S=k$ gives the last isomorphism. By
Proposition~\ref{prop:triangle} the inverse composite sends
$[P]\otimes[vL_k(E)]$ to $[P\tk vL_k(E)]$. The vertex classes
generate, so this is the external product. Now use induction on $r$.

For one vertex and $s_j+1$ loops, $\partial_E$ is multiplication
by $-s_j$. Thus $K_0(L_k(1,s_j+1))\simeq\Z/s_j\Z$ with the free
module of rank one corresponding to $\overline{1}$. Tensoring gives
$K_0(R)\simeq\Z/g\Z$ with $[R]\mapsto\overline{1}$.

Fix $j$ and let $S$ be the tensor product of the remaining factors.
Writing $M[a]=\ker(a\colon M\to M)$, we obtain from \eqref{eq:graph}
\begin{equation}\label{eq:coeff}
 0\longrightarrow K_i(S)/s_jK_i(S)\longrightarrow K_i(R)
  \longrightarrow K_{i-1}(S)[s_j]\longrightarrow 0 .
\end{equation}
Both end terms are killed by $s_j$. Hence $s_j^2K_i(R)=0$ for
each $j$. Since $\gcd_j(s_j^2)=g^2$, we obtain $g^2K_i(R)=0$.
\end{proof}

\begin{proof}[Proof of the first assertion of Theorem~\ref{thm:kt}]
Take $s_j=s$ for all $j$ in Theorem~\ref{thm:graphs}.
In particular $K_0(B_r)=\Z/2\Z$ with generator $[B_r]$ and
$4K_1(B_r)=0$ when $s=2$.
\end{proof}

One can determine the order of $[B_r]$ using $\KH$ alone. Consider
\[
 \Z/s\Z\xrightarrow{\overline{1}\mapsto[B_r]}K_0(B_r)
                   \longrightarrow KH_0(B_r)\simeq\Z/s\Z .
\]
The first map is well defined by the Leavitt relations. Starting
with $KH_i(k)=0$ for $i<0$, the graph triangle
\cite[Example~8.7]{ABC} gives $KH_i(B_r)=0$ for $i<0$ and
$KH_0(B_r)=\Z/s\Z$ by induction. The vertex map shows that the
composite is an isomorphism. See also \cite[Theorem~4.2 and
Example~4.7]{Tab}. Thus $[B_r]$ generates a direct summand of
$K_0(B_r)$. Proposition~\ref{prop:product} shows that this
summand is the whole group.

Suppose that $\operatorname{char} k=p>0$. By
\cite[Lemma~3.11(i)]{BLR}, the comparison
$K_1(B_r)\to KH_1(B_r)$ becomes an isomorphism after inverting
$p$. Since the graph triangle gives $KH_1(B_r)\tZ\mathbb Q=0$,
this already implies that $K_1(B_r)$ is torsion.
Theorem~\ref{thm:graphs} gives the bound $s^2$ over every field.

\begin{example}
For $r=2$, \eqref{eq:coeff} and $K_1(k)=k^\times$ give
\[
 0\longrightarrow k^\times/(k^\times)^s\longrightarrow K_1(B_2)
        \longrightarrow\Z/s\Z\longrightarrow 0.
\]
Thus $K_1(B_2)\simeq\Z/s\Z$ if $k$ is algebraically closed.
\end{example}

\section{The monoidal category of Khovanov and Tian}\label{sec:envelope}

Recall from \cite{KT} that $\C_s$ has objects $X_r=X^{\otimes r}$
for $r\geq0$, with $X_0=\one$. Put $d=s+1$. The generating
morphisms are
\[
 z\colon\one\longrightarrow X,\qquad z^*\colon X\longrightarrow\one,
 \qquad x_i,x_i^*\colon X\longrightarrow X\quad(1\leq i\leq d).
\]
The defining relations are
\begin{equation}\label{eq:relations}
 \begin{gathered}
 z^*z=1_{\one},\quad x_i^*z=0,\quad z^*x_i=0,\quad
 x_i^*x_j=\delta_{ij}1_X,\\
                 zz^*+\sum_{i=1}^d x_i x_i^*=1_X .
 \end{gathered}
\end{equation}
Thus $(z,x_1,\ldots,x_d)$ and $(z^*,x_1^*,\ldots,x_d^*)^{\mathrm t}$
are mutually inverse in the additive closure. This proves
\eqref{intro:relation}.

For a word $w=i_1\cdots i_l$ in $\{1,\ldots,d\}$, set
\[
 x_w=x_{i_1}\cdots x_{i_l},\qquad
 x_w^*=x_{i_l}^*\cdots x_{i_1}^*,\qquad
 z_w=x_wz,\qquad z_w^*=z^*x_w^* .
\]
The empty word is denoted by $\varnothing$ and $x_\varnothing=1_X$.
By \eqref{eq:relations} we have
\begin{equation}\label{eq:orth}
                z_u^*z_w=\delta_{uw}1_{\one}.
\end{equation}
Indeed, cancelling the common prefix of unequal words leaves
a factor $x_i^*x_j$ with $i\ne j$, $x_i^*z$ or $z^*x_i$.
The one-strand relations reduce every word from $\one$ to $X$
to zero or $z_w$, and dually from $X$ to $\one$ to zero or $z_w^*$.
By \eqref{eq:orth} these give bases for the two kinds of short
strands in \cite{KT}.

Recall the ideal $J_r\subseteq A_r$ from Section~\ref{sec:intro}.
Put $1_r=1_{X_r}$ and
\[
 u_r=z\otimes 1_{r-1},\qquad v_r=z^*\otimes 1_{r-1},
       \qquad e_r=u_rv_r.
\]

\begin{lemma}\label{lem:ideal}
For each $r\geq 1$ we have
\[
  e_rA_re_r\simeq A_{r-1},\qquad J_r=A_re_rA_r,\qquad
                         A_r/J_r\simeq B_r .
\]
Moreover, $J_r$ has a directed system of idempotent local units
$f$ satisfying $fe_r=e_r=e_rf$.
\end{lemma}

\begin{proof}
Since $v_ru_r=1_{r-1}$, we have inverse ring isomorphisms $A_{r-1}\rightleftarrows e_rA_re_r$ given by
\[
          a\longmapsto u_rav_r,\qquad b\longmapsto v_rbu_r .
\]
For $a\colon X_{r-1}\to X_r$ and $b\colon X_r\to X_{r-1}$,
$ab=(av_r)e_r(u_rb)$. This gives $J_r=A_re_rA_r$.

By the diagram basis theorem of Khovanov and Tian
\cite[Section~2]{KT}, $J_r$ is spanned by the diagrams with fewer
than $r$ long strands. Indeed, a diagram with $l<r$ long strands
factors through $X_l$, a retract of $X_{r-1}$, and a composite
through $X_{r-1}$ has at most $r-1$ long strands. For $r=1$,
setting $zz^*=0$ in \eqref{eq:relations} gives $L_k(1,d)$.
Modulo $J_r$ the labels on the $r$ long strands multiply
independently. Hence $A_r/J_r\simeq L_k(1,d)^{\otimes r}$.

Let $F$ run through the finite sets of words containing
$\varnothing$. Put
\begin{equation}\label{eq:units}
 p_F=\sum_{w\in F}z_wz_w^*,\qquad
 f_F=1_r-(1_X-p_F)^{\otimes r}.
\end{equation}
By \eqref{eq:orth}, $p_F$ is an idempotent. Expanding $f_F$
shows that $f_F\in J_r$. If $F\subseteq F'$, then
\[
         f_F f_{F'}=f_F=f_{F'}f_F,\qquad
         f_Fe_r=e_r=e_rf_F .
\]
Each basis diagram $D$ in $J_r$ has a short strand labelled
$z_u$ at the top and one labelled $z_w^*$ at the bottom. For $u,w\in F$,
\[
 (1_X-p_F)z_u=0,\quad z_w^*(1_X-p_F)=0,\qquad f_FD=D=Df_F.
\]
A finite set of diagrams requires only finitely many labels.
\end{proof}

The following lemma gives the exact sequence we need for all $s$.

\begin{lemma}\label{lem:milnor}
Let $A$ be a unital $k$-algebra, $e^2=e\in A$, $J=AeA$ and
$B=A/J$. Suppose that $J$ has a directed system of idempotent
local units $f$ with $fe=ef=e$. Then there is an exact sequence
\begin{equation}\label{eq:milnor}
 K_1(B)\xrightarrow{\delta}K_0(eAe)\xrightarrow{i_*}
                  K_0(A)\xrightarrow{q_*}K_0(B),
\end{equation}
where $i_*$ is induced by $-\otimes_{eAe}eA$ and $q_*$ by the
quotient homomorphism.
\end{lemma}

\begin{proof}
Let $J^+=k\oplus J$ be the unitization. Consider the pullback
square of unital rings
\[
\begin{tikzcd}[column sep=3.2em,row sep=1.4em]
 J^+\arrow[r,"\alpha"]\arrow[d,"\epsilon"'] &
 A\arrow[d,"q"]\\
 k\arrow[r] & B ,
\end{tikzcd}
\qquad
 \begin{aligned}
 \alpha(\lambda,x)&=\lambda 1_A+x,\\
 \epsilon(\lambda,x)&=\lambda .
 \end{aligned}
\]
The Mayer--Vietoris sequence for a Milnor square
\cite[Theorem~III.2.6]{Wei} gives
\[
 K_1(B)\longrightarrow K_0(J^+)
   \xrightarrow{(\alpha_*,\epsilon_*)}K_0(A)\oplus K_0(k)
   \xrightarrow{q_*-\iota_*}K_0(B),
\]
where $\iota\colon k\to B$ is the structure map. Restricting to
pairs $(x,0)$ in $K_0(A)\oplus K_0(k)$ gives the exact sequence
\[
 K_1(B)\longrightarrow\ker\epsilon_*
  \xrightarrow{\alpha_*}K_0(A)\xrightarrow{q_*}K_0(B).
\]

Since $J=\bigcup_f fAf$, we have $J^+=\colim_f(k\oplus fAf)$.
Under the isomorphism
\[
 k\oplus fAf\xrightarrow{\ \sim\ }k\times fAf,\qquad
              (\lambda,x)\longmapsto(\lambda,\lambda f+x),
\]
the transition map for $f\leq f'$ (i.e., $ff'=f=f'f$) is
\[
 k\times fAf\longrightarrow k\times f'Af',\qquad
              (\lambda,y)\longmapsto(\lambda,y+\lambda(f'-f)).
\]
By \cite[II.2.1.6]{Wei} and exactness of filtered colimits,
$\ker\epsilon_*\simeq\colim_f K_0(fAf)$. On these kernels the
transition maps send an idempotent matrix to the same matrix
viewed in the larger corner.

Since $(fAf)e(fAf)=fAeAf=fJf=fAf$, the idempotent $e$ is full
in $fAf$. For $p^2=p\in M_m(eAe)$ the Morita isomorphism and
the map induced by $\alpha$ act on column modules by
\[
 [p(eAe)^m]\longmapsto[p(fAf)^m]\longmapsto[pA^m].
\]
These maps are compatible with the inclusions of corners. Thus
$\ker\epsilon_*\simeq K_0(eAe)$ and the induced map is $i_*$.
\end{proof}

\begin{proposition}\label{prop:Ar}
For each $r\geq 0$, $K_0(A_r)$ is infinite cyclic with generator
$[A_r]$. For $r\geq 1$, the map $i_r\colon K_0(A_{r-1})\to K_0(A_r)$
induced by $-\otimes_{A_{r-1}}e_rA_r$ satisfies
\[
                    i_r([A_{r-1}])=-s[A_r].
\]
\end{proposition}

\begin{proof}
Tensoring \eqref{intro:relation} on the right with $X_{r-1}$ and
applying $\Hom(X_r,-)$ gives
\[
 X_r\simeq X_{r-1}\oplus X_r^{\oplus(s+1)},\qquad
 A_r\simeq e_rA_r\oplus A_r^{\oplus(s+1)}.
\]
Indeed, $a\mapsto u_ra$ identifies $\Hom(X_r,X_{r-1})$ with
$e_rA_r$, with inverse $b\mapsto v_rb$. This is an isomorphism
of $(A_{r-1},A_r)$-bimodules, where $c\cdot b=(u_rcv_r)b$
for $c\in A_{r-1}$. Thus $[e_rA_r]=-s[A_r]$.

Put $\eta_r\colon\Z\to K_0(A_r)$, $1\mapsto[A_r]$.
Since $A_0=k$, $\eta_0$ is an isomorphism.
Suppose that $\eta_{r-1}$ is an isomorphism. By Theorem~\ref{thm:graphs} the boundary
$K_1(B_r)\to K_0(A_{r-1})$ vanishes, since its source is torsion
and its target is torsion-free. Also $[A_r]$ maps to $[B_r]$,
which generates $K_0(B_r)$. By Lemmas~\ref{lem:ideal}
and~\ref{lem:milnor} we have a commutative diagram with exact rows
\begin{equation}\label{eq:comparison}
\begin{tikzcd}[column sep=1.55em,row sep=1.6em]
 0\arrow[r]&\Z\arrow[r,"-s"]\arrow[d,"\eta_{r-1}"']&
 \Z\arrow[r]\arrow[d,"\eta_r"]&
 \Z/s\Z\arrow[r]\arrow[d,"\sim"]&0\\
 0\arrow[r]&K_0(A_{r-1})\arrow[r,"i_r"']&
 K_0(A_r)\arrow[r]&K_0(B_r)\arrow[r]&0 .
\end{tikzcd}
\end{equation}
The right vertical map sends $\overline{1}$ to $[B_r]$.
Hence $\eta_r$ is an isomorphism.
\end{proof}

\begin{proof}[Completion of the proof of Theorem~\ref{thm:kt}]
Let $\mathcal R_r$ be the full subcategory of $\D_s$
consisting of the direct summands of finite direct sums of $X_r$.
Since $X_{r-1}$ is a retract of $X_r$, we have
\[
 \mathcal R_0\subseteq\mathcal R_1\subseteq\cdots,\qquad
                  \D_s=\bigcup_{r\geq 0}\mathcal R_r .
\]
The equivalence $\Hom(X_r,-)\colon\mathcal R_r\xrightarrow{\sim}\pr A_r$
identifies the inclusion $\mathcal R_{r-1}\subseteq\mathcal R_r$
with $-\otimes_{A_{r-1}}e_rA_r$. Indeed, composition gives
\[
 \Hom(X_{r-1},Y)\otimes_{A_{r-1}}\Hom(X_r,X_{r-1})
 \longrightarrow\Hom(X_r,Y),\qquad f\otimes g\longmapsto f\circ g.
\]
This map is balanced since $(fa)g=f(ag)$ for $a\in A_{r-1}$.
It is an isomorphism for $Y=X_{r-1}$, hence for finite direct
sums of $X_{r-1}$ and their direct summands.

Every object and every finite collection of direct sum relations
occur in some $\mathcal R_r$. By Proposition~\ref{prop:Ar} we obtain
\[
 \spK(\D_s)\simeq\colim_r K_0(A_r)
  \simeq\colim\bigl(\Z\xrightarrow{-s}\Z\xrightarrow{-s}\Z
                         \xrightarrow{-s}\cdots\bigr)
  \simeq\Z[1/s].
\]
The element $a$ at the $r$-th stage goes to $a(-1/s)^r$.
Since $[X_r][X_u]=[X_{r+u}]$ and $X_0=\one$, the resulting
isomorphism is multiplicative.
\end{proof}

We record the change of coefficients needed in Section~\ref{sec:completion}.
For an additive category $\A$ denote its idempotent completion by
$\A^\natural$.

\begin{corollary}\label{cor:laurent}
Let $T=k[u_1^{\pm1},\ldots,u_b^{\pm1}]$, $b\geq0$.
Extension of scalars induces isomorphisms
\[
 K_0(A_r)\xrightarrow{\ \sim\ }K_0(A_r\tk T)\quad(r\geq0),\qquad
 \spK(\D_s)\xrightarrow{\ \sim\ }\spK\bigl((\D_s)_T^\natural\bigr).
\]
\end{corollary}

\begin{proof}
Evaluation at $u_j=1$ splits the first map. We show by induction
on $r$ that $[A_r\tk T]$ generates $K_0(A_r\tk T)$. For $r=0$
this is Laurent invariance for the field $k$. For $r\geq1$ the
ideal $J_r\tk T$ is generated by $e_r\otimes1$. The idempotents
$f_F\otimes1$ of \eqref{eq:units} are local units, since finitely
many coefficients have a common local unit. Lemmas~\ref{lem:ideal}
and~\ref{lem:milnor} give a sequence exact at the middle term
\[
 K_0(A_{r-1}\tk T)\longrightarrow K_0(A_r\tk T)
                         \longrightarrow K_0(B_r\tk T).
\]
Tensoring the decomposition of $A_r$ in the proof of
Proposition~\ref{prop:Ar} with $T$ shows that the first map sends
$[A_{r-1}\tk T]$ to $-s[A_r\tk T]$. Since $k[u^{\pm1}]$ is the
Leavitt path algebra of a single loop, Theorem~\ref{thm:graphs}
gives $K_0(B_r\tk T)\simeq\Z/s\Z$ with generator $[B_r\tk T]$.
The assertion follows by exactness and the induction hypothesis.

In $(\D_s)_T^\natural$, the closures $\operatorname{add}(X_r)$
under finite sums and summands form an increasing union equal to
the whole category. Since $\operatorname{add}(X_r)
\simeq\pr(A_r\tk T)$, passing to the direct limit as above gives
the second isomorphism.
\end{proof}

\section{The quotient of Laugwitz and Qi}\label{sec:old}

We keep the notation of Section~\ref{sec:intro}. From now on
we assume that $k$ contains a primitive $N$-th root of unity $q$.

Write $H_i=k[d_i]/(d_i^{p_i})$, so $H=\bigotimes_i H_i$.
Let $\grmod H$ be the category of finite-dimensional graded right
$H$-modules with morphisms of degree zero. Since $H$ is commutative,
the rule $x\cdot h=h x$ identifies graded left and right $H$-modules.
Under this identification we use the tensor product of
\cite[Lemma~3.11]{LQ} in the given order of the factors, as in
\eqref{eq:tensor}. The class of $k\sh1$ is $v$. Replacing $v$ by
$v^{-1}$ preserves the ideals considered below. Put
\[
 f_i(v)=1+v^{h_i}+\cdots+v^{(p_i-1)h_i}
       =\frac{1-v^n}{1-v^{h_i}},\qquad F=\prod_i f_i,\qquad w_i=F/f_i.
\]
The algebra $H$ is graded Frobenius. Its trace takes the coefficient
of $\prod_i d_i^{p_i-1}$. The character
$\chi(M)=\sum_j(\dim_k M_j)v^j$ identifies $K_0(\grmod H)$ with
$\Lambda$, by the filtration by internal degree. The characters of
$H,V_i,W_i$ are $F,f_i,w_i$, respectively. Every graded projective
is a sum of shifts of $H$. The stable category $\T=\sg H$ therefore
has Grothendieck ring $\Lambda/(F)$, as in \cite[Lemma~5.14]{LQ}.

\begin{lemma}\label{lem:old}
Suppose that $t\geq2$. Let $\I$ be the thick tensor ideal of
$\T$ in \cite[Definitions~4.5 and~4.12, Theorem~5.5]{LQ}.
Then
\[
 \I=\thick_{\T}\{W_i\sh a\mid 1\leq i\leq t,\ a\in\Z\},
 \qquad
 \operatorname{im}\bigl(K_0(\I)\to K_0(\T)\bigr)=(w_1,\ldots,w_t)/(F).
\]
\end{lemma}

\begin{proof}
By definition, each object of $\I$ is stably isomorphic to a
direct sum of modules $M_i$, where $M_i$ is a summand of a
module filtered by shifts of $W_i$. This gives one inclusion in
the first equality. The other follows since $\I$ is thick and
contains all $W_i\sh a$.

Put
$\T_i=\thick_\T\{W_i\sh a\mid a\in\Z\}$. Since $H$ is free over
$H_i$, induction and restriction induce adjoint triangle functors
on the stable categories. We have $W_i=k\otimes_{H_i}H$, whereas
$W_j$ restricts to a free $H_i$-module for $j\ne i$. Hence
\[
 \Hom_{\T}(W_i\sh a,W_j\sh b[r])=0
                  \qquad(i\ne j,\ a,b,r\in\Z).
\]
It follows that the $\T_i$ are pairwise orthogonal. Their direct
sum is thick since both cones and idempotents can be taken
componentwise. Indeed, $\T$ is Krull--Schmidt since the nonprojective
indecomposables still have local endomorphism rings in $\T$.
Thus $\I=\bigoplus_i\T_i$.

Let $H_{\widehat i}$ be the subalgebra generated by the $d_j$ with
$j\ne i$. Restriction to $H_{\widehat i}$ kills $\T_i$ in the
stable category since $W_i$ restricts to a free module of rank one.
Every representative of an object in $\T_i$ is therefore graded
projective over $H_{\widehat i}$, hence graded free since this
algebra is connected and finite-dimensional. Its character is
divisible by $w_i$. The shifts of $W_i$ give the reverse inclusion.
\end{proof}

\begin{proof}[Proof of the ring formula in Theorem~\ref{thm:published}]
For $t=1$ the ideal of \cite[Definition~4.5]{LQ} is zero in $\T$ and $F=\Phi_n(v)$. Suppose
$t\geq2$. The exact sequence on Grothendieck groups for a Verdier
quotient by a thick subcategory gives
\[
 K_0(\OO)\simeq\Lambda/(w_1,\ldots,w_t).
\]
Here we have used $F=f_iw_i$.

Put $y=v^c$ and $[a]_y=1+y+\cdots+y^{a-1}$. Since $m$ is squarefree,
\[
 f_i=\frac{[m]_y}{[m/p_i]_y}
     =\prod_{\substack{d\mid m\\p_i\mid d}}\Phi_d(y).
\]
Each $\Phi_d(y)$ with $d>1$ dividing $m$ occurs $\omega(d)$ times
in $F$. It follows that
\[
 F=[m]_yD_m(y),\qquad w_i=D_m(y)[m/p_i]_y .
\]
For $a>b>0$ we have
\[
 ([a]_y,[b]_y)=([a]_y-y^{a-b}[b]_y,[b]_y)=([a-b]_y,[b]_y).
\]
Since $\gcd_i(m/p_i)=1$, the Euclidean algorithm gives
$([m/p_i]_y\mid 1\leq i\leq t)=(1)$ in $\Z[y]$. It follows that
$(w_1,\ldots,w_t)=(D_m(y))$. If we omit $w_i$, the same argument
with $\gcd_{\ell\ne i}(m/p_\ell)=p_i$ gives
\[
             (w_\ell\mid\ell\ne i)=(D_m(y)[p_i]_y).
\]

For a root of unity $\xi$ of order $e$, the order of $\xi^c$ is
$e/\gcd(e,c)$. This equals $m$ precisely when $e=n$, since $m$ is
squarefree and every prime divisor of $c$ divides $m$. Hence
$\Phi_m(v^c)=\Phi_n(v)$. For $t=2$ this is $D_m(v^c)$.
For $t\geq3$, the monic gcd of the $w_\ell$ with $\ell\ne i$
contains $\Phi_n(v)$ with multiplicity $t-1$, whereas $f_i$
contains it once (compare \cite[p.~575]{LQ}). In particular,
$D_m(v^c)/\Phi_n(v)$ represents a nonzero element of square zero
in $K_0(\OO)$.
\end{proof}

\begin{example}\label{ex:30}
For $n=30$, the three characters of the $V_i$ are
\[
 1+v^{15},\qquad 1+v^{10}+v^{20},\qquad
 1+v^6+v^{12}+v^{18}+v^{24}.
\]
Each contains $\Phi_{30}$ once, so each $w_i$ contains it twice.
Theorem~\ref{thm:published} gives
\[
 K_0(\mathcal O_{30}^{\mathrm{LQ}})
  \simeq\Lambda/(\Phi_6\Phi_{10}\Phi_{15}\Phi_{30}^2).
\]
The ranks over $\Z$ of this ring and $\mathbb O_{30}$ are $30$
and $8$, respectively. These are also their ranks over $\Z[1/30]$
after inverting $30$.
\end{example}

\section{Graded objects and the Grothendieck ring}\label{sec:graded}

\subsection{Graded objects with coefficients}\label{sec:def}

Let $\A$ be as in Theorem~\ref{thm:local}. We choose small models
and take additive $k$-linear strong monoidal functors between them.

\begin{definition}
An object $M$ of $\E(\A)$ is a family $(M_j)_{j\in\Z}$ of objects of
$\A$ with finite support, together with commuting morphisms
\[
 d_i\colon M_j\longrightarrow M_{j+h_i},\qquad d_i^{p_i}=0
                  \quad(1\leq i\leq t).
\]
Morphisms are families of degree zero commuting with the $d_i$.
For $U\in\grmod H$ and $P\in\A$ let $U\boxtimes P$ have components
$U_j\tk P$, where tensoring with a finite-dimensional vector space
denotes the corresponding copower. Thus $k\sh a\boxtimes P=P\sh a$.
\end{definition}

Define $(M\otimes M')_r=\bigoplus_{a+b=r}M_a\otimes M'_b$. On the
summand $M_a\otimes M'_b$ put
\begin{equation}\label{eq:tensor}
 d_i=d_i\otimes1+q^{h_i a}1\otimes d_i .
\end{equation}
This is the tensor rule of \cite[Lemma~3.11]{LQ}. For $i\ne j$
we have $h_ih_j/N=m/(p_ip_j)\in\Z$, so $q^{h_ih_j}=1$.
Also $q^{h_i^2}$ has order $p_i$. Thus the $d_i$ commute and
$d_i^{p_i}=0$ by the quantum binomial formula. On three factors
of degrees $a,b,e$, either association gives the coefficients
$1,q^{h_i a},q^{h_i(a+b)}$. The unit is $\one_\A\sh0$.
No symmetry of $\A$ is needed.

Let $\N(\A)$ be the full subcategory of $\Kb(\E(\A))$ consisting
of complexes $M^\bullet$ for which each $M_j^\bullet$ is
contractible in $\A$. Put
\[
 \B(\A)=\Kb(\E(\A))/\N(\A),\qquad
 \J(\A)=\thick_{\B(\A)}
       \{V_i\sh a\boxtimes P\mid i=1,\ldots,t,\ a\in\Z,\ P\in\A\}.
\]
Here and below $\thick$ denotes closure under isomorphisms,
translations, cones and direct summands. The internal shift is
written $\sh a$ and the cohomological shift is written $[a]$.

\begin{lemma}\label{lem:tensor}
The subcategories $\N(\A)$ and $\J(\A)$ are thick two-sided tensor
ideals in their respective categories. The quotient
\[
                    \Q_n(\A)=\B(\A)/\J(\A)
\]
is monoidal triangulated and functorial in $\A$.
\end{lemma}

\begin{proof}
Use the signed total tensor product. The kernels of the internal
degree functors $\Kb(\E(\A))\to\Kb(\A)$ intersect in $\N(\A)$.
This subcategory is thick and is a two-sided tensor ideal, since
tensoring a contractible complex on either side preserves
contractibility.

A short exact sequence of complexes which splits in each bidegree
after forgetting the $d_i$ gives a triangle in $\B(\A)$. Indeed,
the map from the cone of the first morphism to the third term
has contractible cone in each internal degree. Since $h_i>0$,
the components of internal degree at least $j$ form a subobject.
Filtering first by cohomological degree and then by internal degree
shows that the $P\sh a$ generate $\B(\A)$ by triangles.

Put $U=V_i\sh a\boxtimes P$. By \eqref{eq:tensor},
\[
 U\otimes Q\sh b\simeq V_i\sh{a+b}\boxtimes(P\otimes Q),\quad
 Q\sh b\otimes U\simeq V_i\sh{a+b}\boxtimes(Q\otimes P).
\]
For the second isomorphism multiply the $l$-th component,
starting at $l=0$, by $q^{-lh_i b}$. Exactness on both sides
now gives the assertion for $\J(\A)$. The tensor product descends
to the quotient. A coefficient functor acts componentwise.
\end{proof}

\begin{proposition}\label{prop:char}
Put $R=\spK(\A)$, and let $v$ commute with $R$. The character
\[
 \chi(M^\bullet)=\sum_{u,j}(-1)^u[M_j^u]v^j
\]
induces a ring isomorphism $K_0(\B(\A))\simeq R[v,v^{-1}]$.
In particular there is a surjective ring homomorphism
\begin{equation}\label{eq:surj}
 R[v,v^{-1}]/(f_1,\ldots,f_t)\longrightarrow K_0(\Q_n(\A)),
     \qquad [P]v^a\longmapsto [P\sh a].
\end{equation}
\end{proposition}

\begin{proof}
Each coefficient of $\chi$ is an Euler characteristic in $\Kb(\A)$.
The total tensor product gives multiplicativity, and the filtrations
in Lemma~\ref{lem:tensor} give
\[
 [M^\bullet]=\sum_{u,j}(-1)^u[M_j^u\sh j].
\]
Thus $[P]v^a\mapsto[P\sh a]$ is the inverse. The quotient functor
is surjective on objects and kills $V_i\boxtimes P$, of character
$[P]f_i$. This gives \eqref{eq:surj}.
\end{proof}

\begin{corollary}\label{cor:shift}
In $\Q_n(\A)$ there is a natural isomorphism $M\sh n\simeq M[-2]$.
\end{corollary}

\begin{proof}
Fix $i$. In $\grmod H$ we have
\[
 0\longrightarrow k\sh n\longrightarrow V_i\sh{h_i}
 \xrightarrow{d_i}V_i\longrightarrow k\longrightarrow0,
\]
where the first map sends $1$ to $d_i^{p_i-1}$. Apply
$-\boxtimes\one_\A$ and split the sequence at the image of the
middle map. The two resulting triangles in $\B(\A)$ give an
isomorphism $\one\simeq\one\sh n[2]$ in $\Q_n(\A)$ since both
middle terms vanish there. Tensoring on the left by $M$ gives the
assertion, as $M\otimes\one\sh n=M\sh n$ by \eqref{eq:tensor}.
\end{proof}

\subsection{Contractions and the Grothendieck ring}\label{sec:contraction}

For squarefree $n$, Mirmohades \cite[Theorem~2.4]{Mi2} proved
that $(f_1,\ldots,f_t)=(\Phi_n)$. For arbitrary $n$ this follows
by applying the squarefree case to $m$ and substituting $y=v^c$.
To prove injectivity
in \eqref{eq:surj}, we need a description of this ideal with
coefficients in an arbitrary abelian group.
Every $j\in\Z$ has a unique expression
\begin{equation}\label{eq:crt}
 j=b+\sum_{i=1}^t r_i h_i+un,\qquad
 0\leq b<c,\quad 0\leq r_i<p_i,\quad u\in\Z .
\end{equation}
Indeed, $b$ is the residue of $j$ modulo $c$, and
$r_i(m/p_i)\equiv(j-b)/c\pmod{p_i}$ determines $r_i$.

\begin{lemma}\label{lem:differences}
Let $G$ be an abelian group. For $z=\sum_j z_jv^j\in G\tZ\Lambda$
put
\[
 \Delta_{b,\ell}(z)=\sum_{u\in\Z}\sum_{\varepsilon\in\{0,1\}^t}
 (-1)^{|\varepsilon|}
 z_{b+\sum_i(\ell_i+\varepsilon_i)h_i+un},
 \quad 0\leq b<c,\quad 0\leq\ell_i\leq p_i-2 .
\]
Their common kernel is $\sum_i f_i(G\tZ\Lambda)$. Moreover, evaluation
at $\zeta_n$ induces an isomorphism
\[
 \Lambda/(f_1,\ldots,f_t)\xrightarrow{\ \sim\ }\mathbb O_n .
\]
\end{lemma}

\begin{proof}
Since $v^n-1=(v^{h_i}-1)f_i$, we may first reduce modulo
$v^n-1$. By \eqref{eq:crt}, for each $b$ the coefficients form an
array indexed by $\prod_i\{0,\ldots,p_i-1\}$. The multiples of
$f_i$ are exactly the sums of arrays supported on a line parallel
to the $i$-th axis and constant along that line. In fact translating
the exponents of $f_i$ runs once through all residues on such a line.

For each $i$ the sequence
\[
 0\longrightarrow\Z\xrightarrow{\mathrm{diag}}\Z^{p_i}
 \xrightarrow{\partial_i}\Z^{p_i-1}\longrightarrow0,\qquad
 \partial_i(a)_l=a_l-a_{l+1},
\]
is split exact. The components of $1_G\otimes\bigotimes_i\partial_i$
are the $\Delta_{b,\ell}$ for fixed $b$. By the splittings, the
kernel is the sum of the subgroups with a diagonal factor in
some position. This proves the first assertion for arbitrary $G$.

For $G=\Z$ the first $p_i-1$ coordinate vectors form a basis
modulo the diagonal. Thus the monomials $v^{b+\sum_i r_i h_i}$
with $0\leq b<c$ and $0\leq r_i\leq p_i-2$ form a basis of the
quotient. Its rank is $c\prod_i(p_i-1)=\varphi(n)$.
Since $\zeta_n^{h_i}$ has order $p_i$, evaluation gives a
surjection onto $\On$ between free groups of the same rank.
\end{proof}

For one operator the usual contraction of a higher complex has
alternating differentials $d$ and $d^{p-1}$, see
\cite[Section~4]{CSW}. Using \eqref{eq:crt} we can contract in
all $t$ directions with a single internal grading.

Fix $b,\ell$ as in Lemma~\ref{lem:differences}. For $M\in\E(\A)$
define a bounded cochain complex in $\A$ by
\begin{equation}\label{eq:functor}
 C_{b,\ell}(M)^j=
 \bigoplus_{\substack{u\in\Z,\ \varepsilon\in\{0,1\}^t\\
                       2u+|\varepsilon|=j}}
 M_{b+\sum_i(\ell_i+\varepsilon_i)h_i+un}.
\end{equation}
On the summand $(u,\varepsilon)$ the $i$-th component of the
differential is
\begin{equation}\label{eq:arrows}
 (-1)^{\varepsilon_1+\cdots+\varepsilon_{i-1}}
 \begin{cases}
 d_i\colon (u,\varepsilon)\longrightarrow(u,\varepsilon+e_i),
                       &\varepsilon_i=0,\\
 d_i^{p_i-1}\colon (u,\varepsilon)\longrightarrow(u+1,\varepsilon-e_i),
                       &\varepsilon_i=1 .
 \end{cases}
\end{equation}
Here $e_i$ is the $i$-th standard basis vector. Both maps raise
the cochain degree by one, since $(p_i-1)h_i=n-h_i$.
The square in each direction is $d_i^{p_i}=0$. The mixed terms
cancel by commutativity and the signs in \eqref{eq:arrows}.

\begin{proposition}\label{prop:contract}
The construction induces a triangle functor
\[
 \overline C_{b,\ell}\colon\Q_n(\A)\longrightarrow\Kb(\A).
\]
For a bounded complex $M^\bullet$ of diagrams, the Euler
characteristic of $\overline C_{b,\ell}(M^\bullet)$ in $R$ is
$\Delta_{b,\ell}(\chi(M^\bullet))$.
\end{proposition}

\begin{proof}
Apply \eqref{eq:functor} termwise to a bounded complex and totalize.
On the term of outer degree $a$ use the outer differential plus
$(-1)^a$ times the differential in \eqref{eq:arrows}.
This gives a triangle functor on homotopy categories, since the
totalization preserves homotopies and mapping cones. The internal
degree filtration has successive quotients which are shifts of
individual component complexes. The functor therefore kills $\N(\A)$.

Consider a generator $V_i\sh a\boxtimes P$ of $\J(\A)$. Its support is
\[
             a,\ a+h_i,\ \ldots,\ a+(p_i-1)h_i .
\]
Write $a$ as in \eqref{eq:crt}, with residue $b'$ and coordinates
$r_j$. Along the support, only the coordinate $r_i$ varies modulo
$p_i$, running through all residues in cyclic order. The complex
is zero unless $b=b'$ and $r_j\in\{\ell_j,\ell_j+1\}$ for every
$j\ne i$. In the latter case exactly two terms remain. If
$\ell_i$ precedes $\ell_i+1$, they are adjacent and the differential
is $\pm d_i$. Otherwise they are the two endpoints in reverse
order and the differential is $\pm d_i^{p_i-1}$. In either case
we obtain a shift of $P\xrightarrow{\pm\id_P}P$.

The kernel is thick, so the functor kills $\J(\A)$ and descends
to $\Q_n(\A)$. The Euler characteristic follows from
$(-1)^{a+2u+|\varepsilon|}=(-1)^{a+|\varepsilon|}$.
\end{proof}

\begin{proposition}\label{prop:coeff}
The map in \eqref{eq:surj} is an isomorphism. In particular
$\spK(\A)\tZ\On\simeq K_0(\Q_n(\A))$ as in Theorem~\ref{thm:local}.
The canonical functor $\Kb(\A)\to\Q_n(\A)$ has a triangulated
left inverse.
\end{proposition}

\begin{proof}
By Proposition~\ref{prop:contract} and Lemma~\ref{lem:differences},
\[
 \ker\bigl(R[v,v^{-1}]\to K_0(\Q_n(\A))\bigr)
 \subseteq\bigcap_{b,\ell}\ker\Delta_{b,\ell}=(f_1,\ldots,f_t).
\]
The reverse inclusion follows from \eqref{eq:surj}. This gives
the required natural isomorphism. On complexes concentrated in
internal degree zero, $\overline C_{0,0}$ recovers the original
complex in $\A$, including its differential.
\end{proof}

\section{Change of coefficients and self-extensions of the unit}\label{sec:change}

\subsection{Change of coefficients}\label{sec:hom}

Write $\B_k,\J_k,\Q_k$ for $\B(\kk),\J(\kk),\Q_n(\kk)$,
respectively. We first compare the two quotients over $k$.

\begin{proposition}\label{prop:scalar}
There is a monoidal Verdier quotient functor $\OO\to\Q_k$.
It is an equivalence for $t\leq2$.
\end{proposition}

\begin{proof}
Over $k$, acyclic complexes of vector spaces are contractible.
Hence $\B_k=\Db(\grmod H)$. Let $\mathcal P$ be its perfect
subcategory. For fixed $i$, the descending filtration of $H$ by
total degree in the variables $d_j$, $j\ne i$, has factors which
are sums of shifts of $V_i$. Thus $\mathcal P\subseteq\J_k$.

The graded stable category equivalence for a self-injective algebra,
see \cite[Theorem~2.10]{Iy}, identifies $\T$ with $\B_k/\mathcal P$.
It is induced by the inclusion of modules as stalk complexes, and so
respects tensor products. Indeed the product is exact over $k$ and
tensoring a projective on either side by an arbitrary module gives
a projective, by filtering the other factor by degree and using
\eqref{eq:tensor}. In fact $k\sh a\otimes H\simeq H\sh a$
by $x\mapsto q^{-a|x|}x$ on homogeneous elements, and
$H\otimes k\sh a\simeq H\sh a$. By successive Verdier localization,
\[
 \Q_k\simeq\T/\thick_{\T}\{V_i\sh a\mid i=1,\ldots,t,\ a\in\Z\}.
\]
For $t=1$ the single $V_1$ is projective. For $t>1$ and $j\ne i$,
filter $W_i$ by the total exponent of the variables other than
$d_i,d_j$. This gives a filtration by shifts of $V_j$.
Lemma~\ref{lem:old} gives the quotient functor
$\OO\to\Q_k$. For $t=2$ we have
$W_1=V_2$ and $W_2=V_1$, so the two ideals coincide.
\end{proof}

For $P\in\A$, the functor $U\mapsto U_P:=U\boxtimes P$ on bounded
complexes induces triangle functors
\[
 \B_k\longrightarrow\B(\A),\qquad \Q_k\longrightarrow\Q_n(\A).
\]
They are natural in $P$ and give extension of coefficients along
$\kk\to\A$ when $P=\one_\A$.

\begin{lemma}\label{lem:hom}
For $P,Q\in\A$ and $U,V\in\B_k$ the natural map
\[
 \Hom_{\A}(P,Q)\tk\Hom_{\B_k}(U,V)
 \longrightarrow \Hom_{\B(\A)}(U_P,V_Q)
\]
is an isomorphism.
\end{lemma}

\begin{proof}
Choose a resolution $F\to U$ by finite sums of shifts of $H$,
with $F$ bounded above. For any bounded complex $Z$ of diagrams
there is a natural isomorphism
\begin{equation}\label{eq:resolve}
 \Hom_{\B(\A)}(U_P,Z)\simeq
       \Hom_{K^-(\E(\A))}(F_P,Z).
\end{equation}
To see this, note that for $M\in\E(\A)$,
\[
 \Hom_{\E(\A)}(H\sh a\boxtimes P,M)=\Hom_{\A}(P,M_a).
\]
Hence every map from $F_P$ to a complex $T$ in $\N(\A)$ is
null-homotopic. Indeed, construct a homotopy downwards from the
highest term of $F_P$. At each step the remaining component is
a cycle in the contractible complex $\Hom_{\E(\A)}(F_P^j,T^\bullet)$.
Thus a denominator $\sigma:Y\to U_P$ induces an isomorphism on
$\Hom_{K^-}(F_P,-)$. Lift $F_P\to U_P$ along $\sigma$ and compose with
$Y\to Z$ to obtain the map in \eqref{eq:resolve}.

For $a\ll0$ truncate $F$ below $a$, replacing $F^a$ by
$\coker(F^{a-1}\to F^a)$. The quasi-isomorphism $F_{\geq a}\to U$
gives a denominator $(F_{\geq a})_P\to U_P$, since its cone is
contractible in each internal degree. Any map $F_P\to Z$ factors
through such a truncation. This proves surjectivity. If a roof
maps to zero, choose $a$ so small that the lift to $Y$, the
homotopy over $U_P$ and the null-homotopy over $Z$ all factor
through the same truncation. This is possible since $Y,U_P,Z$
are bounded. The refined roof is zero, proving \eqref{eq:resolve}.

For $Z=V_Q$ we have an isomorphism of complexes
\[
 \Hom^\bullet_{\E(\A)}(F_P,V_Q)
 \simeq\Hom_\A(P,Q)\tk\Hom^\bullet_{\grmod H}(F,V).
\]
Each degree involves only finitely many terms since $V$ is bounded.
Taking $H^0$ proves the lemma.
\end{proof}

For the passage to the quotient we use the following observation.
A denominator for $\U/\I$ is a morphism whose cone lies in $\I$.

\begin{lemma}\label{lem:den}
Let $\I$ be a thick subcategory of a triangulated category $\U$.
Let $(\sigma_\lambda:Y\to Y_\lambda)$ be a filtered system of
denominators under $Y$. If $\colim_\lambda\Hom_\U(I,Y_\lambda)=0$
for all $I\in\I$, then
\[
 \colim_\lambda\Hom_\U(X,Y_\lambda)\xrightarrow{\ \sim\ }
 \Hom_{\U/\I}(X,Y),\qquad f\longmapsto \sigma_\lambda^{-1}f .
\]
It suffices to test the vanishing on all translates of thick
generators of $\I$.
\end{lemma}

\begin{proof}
Put $F(X)=\colim_\lambda\Hom_\U(X,Y_\lambda)$. Exactness of
filtered colimits makes $F$ cohomological, proving the last
assertion. Since $F$ vanishes on $\I$, it inverts denominators.
Given $X\xrightarrow{f}Z\xleftarrow{a}Y$ with $a$ a denominator,
lift the class of $\sigma_\lambda$ along $F(a)$. After refinement
we obtain $b:Z\to Y_\mu$ with $ba=\sigma_\mu$. Thus
$a^{-1}f=\sigma_\mu^{-1}bf$. Conversely, a map which becomes
zero vanishes after precomposition with a denominator. It factors
through the cone of that denominator and hence represents zero in $F(X)$.
\end{proof}

\begin{proposition}\label{prop:base}
For $P,Q\in\A$ and $U,V\in\Q_k$ there is a natural isomorphism
\[
 \Hom_{\A}(P,Q)\tk\Hom_{\Q_k}(U,V)
 \xrightarrow{\ \sim\ }\Hom_{\Q_n(\A)}(U_P,V_Q).
\]
\end{proposition}

\begin{proof}
Represent $U,V$ by objects of $\B_k$. The denominators
$\sigma:V\to V'$ for $\B_k/\J_k$ form a filtered category
under $V$ by the calculus of fractions
\cite[Tags 04VB and 05RA]{Stacks}. By Lemma~\ref{lem:hom},
\[
 \colim_\sigma\Hom_{\B(\A)}(U_P,V'_Q)
      \simeq\Hom_\A(P,Q)\tk\Hom_{\Q_k}(U,V).
\]
For $U=V_i\sh a[l]$ the right-hand side vanishes for all $P$.
The corresponding $U_P$ are the translates of the generators of
$\J(\A)$. Thus Lemma~\ref{lem:den} applies to the system $\sigma_Q$.
\end{proof}

\begin{proof}[Application to $\D_s$ in Theorem~\ref{thm:local}]
By Theorem~\ref{thm:kt} and Proposition~\ref{prop:coeff},
\[
 K_0(\Q_n(\D_s))\simeq\Z[1/s]\tZ\mathbb O_n
                         \simeq\Z[\zeta_n,1/s].
\]
The composite sends $[X_r\sh a]$ to $(-1/s)^r\zeta_n^a$.
By the diagram basis in \cite{KT}, $\End_{\D_s}(\one)=k$.
Full faithfulness follows from Proposition~\ref{prop:base}
with $P=Q=\one_{\D_s}$.
\end{proof}

\subsection{Self-extensions of the unit}\label{sec:unit}

We put $L=k[z_1^{\pm1},\ldots,z_{t-1}^{\pm1}]$, with $L=k$ for
$t=1$. We first compute the morphisms between shifts of $k$
in $\Q_k$.
For $r\geq0$ put
\[
 g_i(2r)=rn,\qquad g_i(2r+1)=rn+h_i .
\]
The minimal graded resolution $P_i$ of $k_i=H_i/(d_i)$ over $H_i$ has
$P_i^{-\ell}=H_i\sh{g_i(\ell)}$ for $\ell\geq0$.
Its differential out of degree $-\ell$ is multiplication by
$d_i$ for odd $\ell$ and by $d_i^{p_i-1}$ for positive even $\ell$.
The external tensor product $\bigotimes_i P_i$ over $k$ is a
minimal graded $H$-resolution of $k$. Here $H_i$ acts only on
the $i$-th factor.

Let $\beta_i:k\to k\sh n[2]$ be represented on the $i$-th
resolution by the map $P_i\to P_i\sh n[2]$ which is the identity
on corresponding terms in degrees at most $-2$ and zero elsewhere.
Take the identity in all other factors. Up to sign this is
the composite of the connecting maps in Corollary~\ref{cor:shift},
as one sees by truncating $P_i$ after its first two terms.
Products use the internal and cohomological shifts of maps.

\begin{proposition}\label{prop:period}
Let $a,j\in\Z$. Then $\Hom_{\Q_k}(k,k\sh a[j])$ is free of rank one
over $L$ if
\begin{equation}\label{eq:criterion}
 a=un+\sum_i\varepsilon_i h_i,\qquad j=2u+|\varepsilon|,
 \qquad u\in\Z,\quad \varepsilon\in\{0,1\}^t .
\end{equation}
It is zero otherwise. In particular
$\End_{\Q_k}(k)=L$ with $z_i=\beta_t^{-1}\beta_i$ for $i<t$.
\end{proposition}

\begin{proof}
Let $E^{a,j}=\Hom_{\B_k}(k,k\sh a[j])$ and $E=\bigoplus_{a,j}E^{a,j}$.
Applying $\Hom(-,k\sh a)$ to $\bigotimes_iP_i$ gives zero
differentials. Multiplication by $\beta_i$ raises the $i$-th
resolution index by two. Hence, as a module,
\[
 E=\bigoplus_{\varepsilon\in\{0,1\}^t}
 k[\beta_1,\ldots,\beta_t]x_\varepsilon,\qquad
 \deg x_\varepsilon=\Bigl(\sum_i\varepsilon_i h_i,|\varepsilon|\Bigr).
\]
The periods commute. In the $i$-th factor the class of degree one
lifts to a map $P_i\to P_i\sh{h_i}[1]$ whose component in degree
$-\ell$ is $1$ for odd $\ell$ and $-d_i^{p_i-2}$ for positive
even $\ell$. The sign accounts for the differential on the shift
by one. This lift commutes with the period map, also when $p_i=2$.
Taking this lift in the factors with $\varepsilon_i=1$ and the
identity in the others gives $x_\varepsilon$ up to sign. Since
the periods have even degree, each $\beta_i$ is central.

Put $\beta=\prod_i\beta_i$. Each $\beta_i$ is invertible in
$\Q_k$ by Corollary~\ref{cor:shift}. The maps
\[
 k\sh a[j]\xrightarrow{\ \beta^r\ } k\sh{a+rtn}[j+2rt]
 \qquad(r\geq0)
\]
are therefore denominators. For a source $V_i\sh b[l]$ the
transition maps on Hom are zero. Indeed, resolve $V_i$ by the
same tensor product with $P_i$ replaced by $H_i$ in degree zero.
By the K\"unneth formula each class is a sum of external products,
where one sums over the internal degrees with the prescribed total.
In position $i$, composition with $\beta_i$ takes values in
$\Ext^2_{\grmod H_i}(H_i,k\sh d)=0$ for some $d$.
Thus postcomposition with $\beta$ kills every class.
Lemma~\ref{lem:den} gives
\[
 \bigoplus_{a,j}\Hom_{\Q_k}(k,k\sh a[j])
       \simeq E[\beta^{-1}]
       = E[\beta_1^{-1},\ldots,\beta_t^{-1}].
\]
For $f\in E^{a+rtn,j+2rt}$ the inverse sends $f/\beta^r$ to
$(\beta^r\sh a[j])^{-1}f$. It preserves products since $\beta$ is central.

The monomials with exponents $r_i\in\Z$ on the basis element
indexed by $\varepsilon$ have the bidegree in
\eqref{eq:criterion} with $u=\sum_i r_i$. By \eqref{eq:crt} the
pair $(u,\varepsilon)$ is unique when it exists. For fixed sum the
exponent vectors differ by the lattice with basis $e_i-e_t$,
$i<t$. This proves the assertion.
\end{proof}

Taking $a=0$ forces $\varepsilon=0$ and $u=0$. Hence
$\EE(\Q_k)\simeq L$ in degree zero, as asserted in
Theorem~\ref{thm:local}.
By Proposition~\ref{prop:base} we also have
$\EE(\Q_n(\A))=\End_\A(\one_\A)\tk L$ in degree zero.

For $\OO$ the individual period maps need not be invertible.
We construct denominators from finite subcomplexes of the $P_j$.

\begin{proof}[Proof of the formula for $\EE(\OO)$ in Theorem~\ref{thm:published}]
For $t\leq2$ the assertion follows from Propositions~\ref{prop:scalar}
and~\ref{prop:period}. Suppose $t\geq3$.
We work in $\T=\B_k/\mathcal P$ as in Subsection~\ref{sec:hom}. For $r\geq1$
let $P_j(r)$ be the subcomplex of $P_j$ in degrees $1-2r$ to $0$.
Put
\[
 B_i(r)=k_i\tk\bigotimes_{j\ne i}P_j(r),\qquad
 B(r)=\bigoplus_i B_i(r),\qquad
 B(r)\xrightarrow{\pi_r}k\xrightarrow{\sigma_r}Y_r\longrightarrow B(r)[1],
\]
where the tensor products are external and $\pi_r$ is the sum
of the augmentations. Taking cones in $\B_k$ and passing to $\T$
gives compatible maps of triangles induced by the inclusions
$B(r)\to B(r+1)$ and the identity of $k$. Each term of $B_i(r)$
is a sum of shifts of $W_i$. Thus $\sigma_r$ is a denominator
for $\T/\I$.

We verify Lemma~\ref{lem:den} for these denominators. By stable
induction and restriction, maps from $W_i\sh a[l]$ are computed
after restriction to $H_i$, with source $k_i\sh a[l]$.
For $j\ne i$, $B_j(r)$ restricts to a perfect complex.
After restriction to $H_i$, each $P_j(r)$ in $B_i(r)$ is a
complex of graded vector spaces with cohomology $k$ in degree
zero and $k\sh{rn}$ in degree $1-2r$. The inclusion into
$P_j(r+1)$ induces the identity on the former and zero on the latter.
It is therefore homotopic over $k$ to the augmentation followed
by the section given by $1$ in degree zero. Tensoring with $k_i$
preserves this homotopy over $H_i$. Hence
\[
 \colim_r\Hom_\T(W_i\sh a[l],B(r))
 \xrightarrow{\ \sim\ }\Hom_\T(W_i\sh a[l],k).
\]
The long exact sequences give vanishing for $Y_r$ in the limit.
Lemma~\ref{lem:den} now gives
\[
 \Hom_{\OO}(k,k[l])\simeq\colim_r\Hom_\T(k,Y_r[l]).
\]

If a module $U$ is supported in nonnegative internal degrees, we have
\[
 \Hom_{\B_k}(k,U[l])\xrightarrow{\ \sim\ }\Hom_\T(k,U[l])
                  \qquad(l\in\Z).
\]
For $l>0$ this is the usual stable
description of $\Ext^l$. For $l=0$, a graded free module of rank
one receiving a nonzero map from $k$ has its generator in negative
degree and hence admits no nonzero map to $U$. For $l<0$ the
positive syzygies in a minimal resolution of $U$ are supported
in strictly positive degrees. Filtering by terms extends the
comparison to bounded complexes of such modules, in particular
to $B_i(r)$. For $U=k$, the resolution $\bigotimes_i P_i$ gives
$\Hom_\T(k,k[l])=0$ for $l\ne0$, since all generators in negative
cohomological degrees have positive internal degree.

Consider the term of $B_i(r)$ indexed by $0\leq l_j<2r$ for
$j\ne i$. It is $W_i\sh a$ in degree $-\sum_{j\ne i}l_j$,
where $a=\sum_{j\ne i}g_j(l_j)$. By the tensor resolution,
$\Hom_{\B_k}(k,W_i\sh a[d])$ is one-dimensional precisely when
\[
 d\geq0,\qquad
 g_i(d)=\sum_{j\ne i}\bigl(g_j(l_j)+n-h_j\bigr),
\]
and zero otherwise. Indeed each free factor $H_j$ is injective
with socle in degree $n-h_j$. By \eqref{eq:crt} the equality
forces $d$ even and all $l_j$ odd. Writing $l_j=2a_j-1$ gives
$d=2\sum_{j\ne i}a_j$, so the total degree is
$d-\sum_{j\ne i}l_j=t-1$.

Thus the term filtration gives
\[
 \dim_k\Hom_\T(k,B_i(r)[l])=
 \begin{cases}r^{t-1}&l=t-1,\\0&l\ne t-1.\end{cases}
\]
The same calculation for $B_i(r+1)/B_i(r)$ gives
$\Hom_\T(k,(B_i(r+1)/B_i(r))[t-2])=0$. Hence the transition
maps in degree $t-1$ are injective. Extending a basis at each
step, we may index a basis of the limit by the positive tuples
$(a_j)_{j\ne i}$. Since $t-1\geq2$, the triangles defining
$Y_r$ give $k$ in degree zero and $M$ in degree $t-2$, with
all other groups zero. In particular $M^2=0$ by degree.
\end{proof}

\section{Idempotent completion}\label{sec:completion}

We use the triangulated structure on the idempotent completion
of a triangulated category \cite[Theorem~1.5]{BS}. The tensor
product extends by taking tensor products of idempotents.
It is exact in each variable since triangles in the completion
are summands of triangles.

Recall from Subsection~\ref{sec:criterion} that $\ac$ has the same
objects as $\A$ and morphism spaces $\Hom_\A(P,Q)\tk L$.
Its tensor product is extended $L$-bilinearly.

\begin{theorem}\label{thm:completion}
There is a ring isomorphism
\[
 \spK(\ac^\natural)\tZ\On\xrightarrow{\ \sim\ }K_0(\Q_n(\A)^\natural).
\]
Under the isomorphism of Proposition~\ref{prop:coeff}, the comparison
map is extension of scalars on the first factor. The category
$\Q_n(\A)$ is idempotent complete if and only if
$\spK(\A)\to\spK(\ac^\natural)$ is surjective.
\end{theorem}

\begin{proof}
For $0\leq b<c$ and $0\leq r_i\leq p_i-2$ set
\[
 a(b,r)=b+\sum_i r_i h_i,\qquad
 T_{b,r}(P)=P\sh{a(b,r)}[|r|],\qquad |r|=\sum_i r_i .
\]
Let $\HH$ be the full additive subcategory of $\Q_n(\A)$
generated by these objects under finite direct sums.

By Lemma~\ref{lem:tensor}, it suffices to obtain each $P\sh a$
from $\HH$ by triangles and shifts. Corollary~\ref{cor:shift}
removes the term $un$ in \eqref{eq:crt}. If $r_i=p_i-1$, consider
the internal degree filtration of $V_i\sh{a-(p_i-1)h_i}\boxtimes P$.
This object vanishes in the quotient and its highest factor is
$P\sh a$. Each other factor has one fewer coordinate equal to its
maximum. Induction now gives the assertion.

By Propositions~\ref{prop:base} and~\ref{prop:period},
\[
 \Hom(T_{b,r}(P),T_{b',r'}(Q)[j])=0
 \quad\text{unless}\quad
 b=b',\quad r'-r\in\{0,1\}^t,\quad j=0 .
\]
Indeed, \eqref{eq:criterion} first gives $b=b'$ and then
$r'_i-r_i\equiv\varepsilon_i\bmod p_i$. Since both indices
lie between $0$ and $p_i-2$, this is equality. Thus $u=0$
and the translations cancel. Each diagonal subcategory for
fixed $(b,r)$ is equivalent to $\ac$ by Proposition~\ref{prop:base},
compatibly with composition.

Let $\HH^\natural$ be the closure of $\HH$ under direct summands
in $\Q_n(\A)^\natural$. It is negative, that is,
$\Hom(U,V[j])=0$ for $U,V\in\HH^\natural$ and $j>0$.
Its triangulated closure is dense in $\Q_n(\A)^\natural$.
By \cite[Proposition~5.3.3(1),(3)]{Bon}, the inclusion induces
\[
 \spK(\HH^\natural)\xrightarrow{\ \sim\ }K_0(\Q_n(\A)^\natural).
\]
Order the indices by increasing $|r|$, breaking ties arbitrarily.
Endomorphisms in $\HH$ are block triangular. For an idempotent
$e$ with block diagonal part $f$, put
\[
 u=ef+(1-e)(1-f),\qquad eu=uf,\qquad \operatorname{diag}(u)=1.
\]
Since $u-1$ is strictly block triangular, it is nilpotent.
Thus $u$ is invertible and $e=ufu^{-1}$. Every summand is
isomorphic to a sum of diagonal summands. Taking diagonal blocks
is functorial, so
\begin{equation}\label{eq:blocks}
 \spK(\HH^\natural)\simeq\bigoplus_{b,r}\spK(\ac^\natural).
\end{equation}

We check multiplication. In degree zero Proposition~\ref{prop:base}
identifies $\ac$ with the subcategory on $P\sh0$. Tensoring a
scalar diagram on either side by $P\sh0$ gives the same diagram
with coefficient $P$, naturally also for roofs. Thus the scalar
endomorphisms in a tensor product multiply in $L$. Passing to
summands gives a monoidal functor $\ac^\natural\to\Q_n(\A)^\natural$.
The class $v=[\one\sh1]$ is central, since on degree $j$ the
map $\one\sh1\otimes M\to M\otimes\one\sh1$ given by $q^{-j}$
is natural by \eqref{eq:tensor}. It descends to the quotient
and extends to summands. For $Y\in\ac^\natural$ we write $Y\sh a$ for the image of
$Y$ tensored on the right by $\one\sh a$. As $f_i(v)=0$,
we obtain a ring map
\[
 \spK(\ac^\natural)\tZ\On\longrightarrow K_0(\Q_n(\A)^\natural),
 \qquad [Y]\otimes\zeta_n^a\longmapsto [Y\sh a].
\]
On the basis in Lemma~\ref{lem:differences} this is precisely
the sum of the diagonal inclusions in \eqref{eq:blocks}, up to
the signs $(-1)^{|r|}$. Hence it is an isomorphism and identifies
the comparison map as asserted.

The inclusion $\Q_n(\A)\to\Q_n(\A)^\natural$ is dense. By
\cite[Theorem~2.1]{Tho}, it is an equivalence if and only if it
induces a surjection on $K_0$. Since $\On$ is free of positive
rank over $\Z$, the description of the comparison map gives the
required criterion.
\end{proof}

\begin{proof}[Completion of the proof of Theorem~\ref{thm:local}]
For $\A=\kk$ we have $\ac^\natural\simeq\pr L$ and
$K_0(L)=\Z\cdot[L]$ by Laurent invariance for regular rings.
For $\A=\D_s$ use Corollary~\ref{cor:laurent} with $T=L$.
Thus both categories are idempotent complete by
Theorem~\ref{thm:completion}. The remaining assertions follow
from Propositions~\ref{prop:coeff}, \ref{prop:scalar}, \ref{prop:base}
and~\ref{prop:period}, together with Theorem~\ref{thm:kt}.
\end{proof}

\begin{example}
Suppose $t\geq2$. Put $R=k[x^2,x^3]$ and $\A=\pr R$ with tensor
product over $R$. Then $\ac^\natural\simeq\pr(R\tk L)$. Consider
the pullback
\[
 R\tk L=L[x]\times_{L[\epsilon]/(\epsilon^2)} L,\qquad
                    x\mapsto\epsilon .
\]
The unit $1+(z_1-1)\epsilon$ has nonzero boundary in $K_0(R\tk L)$
by \cite[Theorem~III.2.6]{Wei}. Otherwise its class would come
from $K_1(L[x])\oplus K_1(L)$. Taking determinants contradicts
$L[x]^\times=L^\times$. The boundary specializes to zero at
$z_i=1$ for all $i$, so it is outside the image of $K_0(R)$.
Thus completion can enlarge the Grothendieck ring.
\end{example}

To complete the proof of Theorem~\ref{thm:published}, we construct
a bounded $t$-structure on $\I$.

\begin{proposition}\label{prop:karold}
The category $\OO$ is idempotent complete.
\end{proposition}

\begin{proof}
For $t\leq2$ the assertion follows from Proposition~\ref{prop:scalar}
and Theorem~\ref{thm:local}. Suppose that $t\geq3$. We construct
a simple-minded collection in $\I=\bigoplus_i\T_i$ using the
decomposition in Lemma~\ref{lem:old}.

Fix $i$. Take $0\leq b<c$, $0\leq r_i\leq p_i-2$ and
$0\leq r_j\leq p_j-1$ for $j\ne i$. For $j\ne i$ put
$F_j(u)=H_j\sh{u h_j}$ and let
\[
 R_j(u)=\bigl(F_j(u+1)\xrightarrow{d_j}F_j(u)\bigr),
 \qquad S_{b,r}=k_i\sh{b+r_i h_i}\tk\bigotimes_{j\ne i}R_j(r_j).
\]
The terms of $R_j(u)$ are in degrees $-1,0$, with the first term
omitted if $u=p_j-1$. The tensor products are external.
The $S_{b,r}$ generate $\T_i$ as a thick subcategory. Indeed,
for each $j\ne i$ we recover the factors $F_j(r_j)$ by descending
induction on $r_j$ using the cone triangles for $R_j(r_j)$.
This gives the corresponding shifts of $W_i$. Inducing the
two-extension over $H_i$ gives $W_i\sh n\simeq W_i[-2]$.
The filtration of $H$ by powers of $d_i$ gives the missing shifts
with $r_i=p_i-1$ as in the proof of Theorem~\ref{thm:completion}.

Write $S=S_{b,r}$ and $S'=S_{b',r'}$. In $\B_k$ take the maps
$S'\to S'\sh{an}[2a]$ given by the $a$-th power of the period
map on the $i$-th factor, for $a\geq0$. Their cones are perfect
since the other factors are bounded complexes of free modules
over their respective algebras. Maps from any fixed translate of
$H\sh u$ to these targets eventually vanish. By Lemma~\ref{lem:den},
\[
 \Hom_\T(S,S'[l])\simeq\colim_a
             \Hom_{\B_k}(S,S'\sh{an}[2a+l]).
\]

Resolve $S$ by replacing $k_i$ by $P_i$. The differential in the
$i$-th direction on the Hom complex is zero. In position $j\ne i$
the map from $F_j(u)$ to $F_j(v)$ given by $d_j^e$ has internal
degree $(v+e-u)h_j$, where $0\leq e<p_j$. For a tensor of maps
out of $P_i^{-d}$ and the $F_j(u_j)$ to have internal degree zero,
\[
 g_i(d)=b'-b+(r'_i-r_i)h_i+an+\sum_{j\ne i}(v_j+e_j-u_j)h_j .
\]
By \eqref{eq:crt} we have $b=b'$, $\delta=r'_i-r_i\in\{0,1\}$,
and $p_j$ divides $v_j+e_j-u_j$. This integer lies strictly
between $-p_j$ and $2p_j$, so write it as $\eta_jp_j$ with
$\eta_j\in\{0,1\}$. Thus $d=2a+\delta+2\sum_{j\ne i}\eta_j$.

By the K\"unneth formula we may work with external products
of homogeneous classes of total internal degree zero. On the
$H_i$-factor take $\alpha_{2u}=\beta_i^u$ and
$\alpha_{2u+1}=\beta_i^u\alpha_1$, with $\alpha_1$ as in
Proposition~\ref{prop:period}. The transition $a\mapsto a+1$ is
\[
 \alpha_d\otimes x\longmapsto\alpha_{d+2}\otimes x,\qquad
 (d+2)-2(a+1)=d-2a.
\]
There is no sign since $\beta_i$ has even degree. The formula
for $d$ shows that the same indices occur at every stage.
Hence each transition is an isomorphism.

For $j\ne i$ let $C_{j,\eta_j}$ be the internal degree $\eta_j n$
part of the Hom complex from $R_j(r_j)$ to $R_j(r'_j)$.
For $b=b'$ and $\delta\in\{0,1\}$ this gives
\[
 \Hom_\T(S,S'[l])\simeq
 \bigoplus_{\eta\in\{0,1\}^{t-1}}
 H^{l-\delta-2|\eta|}\Bigl(\bigotimes_{j\ne i}C_{j,\eta_j}\Bigr),
 \qquad |\eta|=\sum_{j\ne i}\eta_j.
\]
Otherwise the group is zero. The complex $C_{j,1}$ is supported
in degrees $-1,0,1$, so a factor with $\eta_j=1$ contributes at
least one to $l$. To compute $H^{\leq0}(C_{j,0})$, put $u=r_j$
and $v=r'_j$. We have
\[
 \Hom_{\grmod H_j}(F_j(u),F_j(v))=
 \begin{cases}k d_j^{u-v}&u\geq v,\\0&u<v.\end{cases}
\]
If $u<v$, the terms in degrees $-1,0$ vanish. If $u=v$, every
chain endomorphism is scalar and the term in degree $-1$ vanishes.
If $u>v$, a chain map is determined by its component in degree
zero. The map $F_j(u)\to F_j(v+1)$ given by $d_j^{u-v-1}$ spans
$C_{j,0}^{-1}$ and its boundary has nonzero component $d_j^{u-v}$
in degree zero. Thus $H^{-1}(C_{j,0})=0$ and $H^0(C_{j,0})$ is
$k$ for $u=v$ and zero otherwise.

Thus a nonzero summand requires $l\geq\delta+|\eta|\geq0$.
In degree zero we obtain $k$ if $(b,r)=(b',r')$ and zero otherwise.
Together with the orthogonality in Lemma~\ref{lem:old}, this
gives a simple-minded collection in $\I$. By
\cite[Proposition~5.4]{KY}, the Hom-finite Krull--Schmidt category
$\I$ admits a bounded $t$-structure. In the stable enhancement
of $\T$ given by its Frobenius model \cite[Theorem~A.19]{AGH},
let $\widetilde{\I}$ be the full stable subcategory over $\I$.
The two halves of this bounded $t$-structure lift to full subcategories
of $\widetilde{\I}$. Orthogonality in $\I$ applies to all nonnegative
suspensions of the source, and truncation
triangles lift to fibre sequences. Hence
$K_{-1}(\widetilde{\I})=0$ by \cite[Theorem~1.1]{AGH}.

The idempotent completion of the stable quotient has homotopy
category equivalent to $(\OO)^\natural$ by
\cite[Propositions~5.14 and~5.15]{BGT}. Localization in nonconnective
$K$-theory \cite[Theorems~8.7 and~9.8]{BGT} gives an exact sequence
\[
 K_0(\T)\longrightarrow K_0((\OO)^\natural)
                  \longrightarrow K_{-1}(\widetilde{\I}).
\]
The first arrow factors through $K_0(\OO)$. Thus the dense
inclusion $\OO\to(\OO)^{\natural}$ is
surjective on $K_0$, hence an equivalence by
\cite[Theorem~2.1]{Tho}.
\end{proof}

\medskip

\section*{Acknowledgments}
The work was supported by the Beijing Natural Science Foundation
(Grant Nos.~1262017, 1252011).

\section*{Declaration of AI use.}
The author used ChatGPT to draft and edit the manuscript.
The author is responsible for the mathematical content of this paper.


\clearpage
\begin{thebibliography}{99}

\bibitem{AGH}
B.~Antieau, D.~Gepner and J.~Heller,
$K$-theoretic obstructions to bounded $t$-structures,
\emph{Invent. Math.} \textbf{216} (2019), 241--300.

\bibitem{ABC}
P.~Ara, M.~Brustenga and G.~Corti\~nas,
$K$-theory of Leavitt path algebras,
\emph{M\"unster J. Math.} \textbf{2} (2009), 5--34.

\bibitem{AC}
P.~Ara and G.~Corti\~nas,
Tensor products of Leavitt path algebras,
\emph{Proc. Amer. Math. Soc.} \textbf{141} (2013), 2629--2639.

\bibitem{AHLS}
P.~Ara, R.~Hazrat, H.~Li and A.~Sims,
Graded Steinberg algebras and their representations,
\emph{Algebra Number Theory} \textbf{12} (2018), 131--172.

\bibitem{BS}
P.~Balmer and M.~Schlichting,
Idempotent completion of triangulated categories,
\emph{J. Algebra} \textbf{236} (2001), 819--834.

\bibitem{BL}
A.~Bartels and W.~L\"uck,
Vanishing of Nil-terms and negative $K$-theory for additive categories,
\emph{Proc. Roy. Soc. Edinburgh Sect. A} \textbf{154} (2024), 1945--2023.

\bibitem{BLR}
A.~Bartels, W.~L\"uck and H.~Reich,
On the Farrell--Jones conjecture and its applications,
\emph{J. Topol.} \textbf{1} (2008), 57--86.

\bibitem{BGHNS}
C.~Barwick, S.~Glasman, M.~Hoyois, D.~Nardin and J.~Shah,
Categorifying rationalization,
\emph{Forum Math. Sigma} \textbf{7} (2019), e42, 15 pp.

\bibitem{BGT}
A.~J.~Blumberg, D.~Gepner and G.~Tabuada,
A universal characterization of higher algebraic $K$-theory,
\emph{Geom. Topol.} \textbf{17} (2013), 733--838.

\bibitem{Bon}
M.~V.~Bondarko,
Weight structures vs.\ $t$-structures: weight filtrations, spectral sequences,
and complexes (for motives and in general),
\emph{J. K-Theory} \textbf{6} (2010), 387--504.

\bibitem{CSW}
C.~Cibils, A.~Solotar and R.~Wisbauer,
$N$-complexes as functors, amplitude cohomology and fusion rules,
\emph{Comm. Math. Phys.} \textbf{272} (2007), 837--849.

\bibitem{CL}
G.~Corti\~nas and X.~Li,
Discretisation in algebraic $K$-theory of independent ample groupoids
and their Steinberg algebras, preprint (2026),
\href{https://arxiv.org/abs/2610.38791}{arXiv:2610.38791}.

\bibitem{CMH}
G.~Corti\~nas and D.~Montero,
Homotopy classification of Leavitt path algebras,
\emph{Adv. Math.} \textbf{362} (2020), 106961.

\bibitem{CM}
G.~Corti\~nas and D.~Montero,
Algebraic bivariant $K$-theory and Leavitt path algebras,
\emph{J. Noncommut. Geom.} \textbf{15} (2021), 113--146.

\bibitem{Haz1}
R.~Hazrat,
A note on the isomorphism conjectures for Leavitt path algebras,
\emph{J. Algebra} \textbf{375} (2013), 33--40.

\bibitem{Haz2}
R.~Hazrat,
Leavitt path algebras are graded von Neumann regular rings,
\emph{J. Algebra} \textbf{401} (2014), 220--233.

\bibitem{Iy}
O.~Iyama,
Tilting Cohen--Macaulay representations,
in \emph{Proceedings of the International Congress of Mathematicians,
Rio de Janeiro 2018}, Vol.~II, 143--180.

\bibitem{KT}
M.~Khovanov and Y.~Tian,
How to categorify the ring of integers localized at two,
\emph{Quantum Topol.} \textbf{10} (2019), 723--775.

\bibitem{KY}
S.~Koenig and D.~Yang,
Silting objects, simple-minded collections, $t$-structures and
co-$t$-structures for finite-dimensional algebras,
\emph{Doc. Math.} \textbf{19} (2014), 403--438.

\bibitem{KN}
J.~Kranz and S.~Nishikawa,
Bernoulli shifts on additive categories and algebraic $K$-theory of wreath products,
\emph{Algebr. Geom. Topol.} \textbf{26} (2026), 321--347.

\bibitem{LQ}
R.~Laugwitz and Y.~Qi,
A categorification of cyclotomic rings,
\emph{Quantum Topol.} \textbf{13} (2022), 539--577.

\bibitem{Les}
T.~Lescure,
On the $K$-theory of algebraic Cuntz--Pimsner rings, preprint (2026),
\href{https://arxiv.org/abs/2603.26222}{arXiv:2603.26222}.

\bibitem{Levy}
I.~Levy,
Categorifying reduced rings,
\emph{Quantum Topol.} \textbf{17} (2026), 665--680.

\bibitem{LS}
W.~L\"uck and W.~Steimle,
Splitting the relative assembly map, Nil-terms and involutions,
\emph{Ann. K-Theory} \textbf{1} (2016), 339--377.

\bibitem{Mi1}
D.~Mirmohades,
Categorification of the ring of cyclotomic integers for products of two primes,
\href{https://arxiv.org/abs/1506.08755}{\mbox{arXiv:1506.08755}} (2015).

\bibitem{Mi2}
D.~Mirmohades,
About categorification of cyclotomic integers and tensored $N$-complexes,
\href{https://arxiv.org/abs/1807.02100}{arXiv:1807.02100} (2018).

\bibitem{Stacks}
The Stacks Project Authors, \emph{Stacks Project},
\href{https://stacks.math.columbia.edu/tag/04VB}{Tag 04VB} and
\href{https://stacks.math.columbia.edu/tag/05RA}{Tag 05RA}.

\bibitem{Tab}
G.~Tabuada,
$\mathbb A^1$-homotopy invariants of corner skew Laurent polynomial algebras,
\emph{J. Noncommut. Geom.} \textbf{11} (2017), 1627--1643.

\bibitem{Tho}
R.~W.~Thomason,
The classification of triangulated subcategories,
\emph{Compos. Math.} \textbf{105} (1997), 1--27.

\bibitem{Weg}
C.~Wegner,
The $K$-theoretic Farrell--Jones conjecture for CAT(0)-groups,
\emph{Proc. Amer. Math. Soc.} \textbf{140} (2012), 779--793.

\bibitem{Wei}
C.~A.~Weibel,
\emph{The $K$-book. An introduction to algebraic $K$-theory},
Graduate Studies in Mathematics, vol.~145, American Mathematical
Society, Providence, RI, 2013.

\end{thebibliography}
\end{document}